\documentclass[11pt,letterpaper]{article}
\usepackage[T1]{fontenc}
\usepackage{lmodern,amsmath,amssymb,amsthm}
\usepackage[margin=1in]{geometry}
\usepackage[hidelinks]{hyperref}
\newtheorem{theorem}{Theorem}[section]
\numberwithin{equation}{section}
\newtheorem{corollary}[theorem]{Corollary}
\newtheorem{proposition}[theorem]{Proposition}
\newtheorem{lemma}[theorem]{Lemma}
\theoremstyle{definition}
\newtheorem{definition}[theorem]{Definition}
\newtheorem{example}[theorem]{Example}
\theoremstyle{remark}
\newtheorem{remark}[theorem]{Remark}
\DeclareMathOperator{\Lip}{Lip}
\DeclareMathOperator{\dist}{dist}
\newcommand{\CAT}{\mathrm{CAT}}
\newcommand{\cone}{C_0X}
\newcommand{\hC}{\widehat C}
\newcommand{\chord}{\operatorname{ch}}
\title{Uniformly Lipschitzian mappings on $\CAT(\kappa)$ spaces\\
via the Euclidean cone}
\author{Rafael Esp\'inola Garc\'ia\thanks{Departamento de An\'alisis
Matem\'atico -- IMUS, Universidad de Sevilla, Spain.
\texttt{espinola@us.es}}
\and Daryl Tingley\thanks{University of New Brunswick (retired), Canada.
\texttt{daryl.tingley@gmail.com}}}
\date{December 2026}

\begin{document}
\maketitle

\begin{abstract}
We study the fixed point threshold for uniformly Lipschitzian maps on
$\CAT(\kappa)$ spaces. For $\kappa>0$ and sets in balls of radius $\rho$ with
$R=\sqrt\kappa\,\rho<\pi/2$, lifting to the Euclidean cone and applying Ma's
recent $\CAT(0)$ theorem gives common fixed points for semigroup actions with a
left invariant mean and uniform Lipschitz bound $L<\frac\pi2\cos R$, together
with an error bound and a H\"older retraction; a spherical Baillon map shows
that the threshold is at most $\frac\pi2\frac{\sin R}{R}$, which is exact on
round caps. For $\kappa<0$ the threshold over the class of all bounded closed
convex sets remains exactly $\pi/2$: Ma's theorem gives the lower bound, and a
hyperbolic Baillon map, transported by metric projections, shows that it
cannot be improved, even on hyperbolic balls of any radius or on sets of
diameter $1$. Individual sets may do better: on $\mathbb R$-trees, which are
$\CAT(\kappa)$ for every $\kappa$, every continuous self-map of a bounded closed
convex set has a fixed point. We also prove
a hyperbolic Lif\v{s}ic inequality that localizes orbits at the curvature
scale, and show that the Lif\v{s}ic characteristic of every complete
$\CAT(0)$ space other than an $\mathbb R$-tree is $\sqrt2$.
\end{abstract}



\section{Introduction}

A self-map $T$ of a metric space $C$ is \emph{uniformly $L$-Lipschitzian} if
$d(T^nx,T^ny)\le L\,d(x,y)$ for all $x,y\in C$ and $n\ge1$. Goebel and Kirk
initiated the study of fixed points of such maps~\cite{gk}, and the
central problem has been to find, for a given class of spaces, the
\emph{threshold}: the largest $L_0$ such that every uniformly $L$-Lipschitzian
self-map of a bounded closed convex set with $L<L_0$ has a fixed point. In
Hilbert space Lif\v{s}ic proved that $L<\sqrt2$ suffices~\cite{lif}, by means
of the characteristic of the space that now bears his name, and Baillon's
fixed-point-free map on the unit ball of $\ell^2$ shows that
$L=\pi/2$ does not~\cite{baillon}. Whether the gap $[\sqrt2,\pi/2)$ could be
closed was asked explicitly by G\'ornicki~\cite{gornicki} and has remained
open for decades. It was recently settled by Ma~\cite{ma}, and
independently by D.~and M.~Tingley~\cite{tingley}: the threshold in Hilbert
space is exactly $\pi/2$. Both proofs reduce the spread of an invariant
mean around its barycenter by the factor $2/\pi$, which comes from a curve
joining two orthogonal directions. Ma's metric version, with nearest-point
projections and Alexandrov angles, gives the same threshold $\pi/2$ on
bounded complete $\CAT(0)$ spaces, including semigroup actions with an
invariant mean, an orbit error bound and a H\"older retraction onto the
common fixed point set.

Spaces of curvature bounded above are a natural setting for this problem.
For $\CAT(0)$ spaces, Dhompongsa, Kirk and Sims showed that the Lif\v{s}ic
characteristic is at least $\sqrt2$, with equality in Hilbert space and value
$2$ for $\mathbb R$-trees~\cite{dks}, so Ma's theorem goes beyond the Lif\v{s}ic
method in this class. For $\CAT(\kappa)$ spaces with $\kappa>0$ some
boundedness is unavoidable: Esp\'inola and Fern\'andez-Le\'on showed that the
standing assumption $\operatorname{diam}<\pi/(2\sqrt\kappa)$ is the natural
one, proved uniform convexity, the Kadec--Klee property and property (P) of
Lim--Xu under it, and derived fixed point theorems for nonexpansive and
uniformly Lipschitzian maps~\cite{efl}. The same paper studies the
Lif\v{s}ic characteristic of $\CAT(\kappa)$ spaces with $\kappa<0$ through the
model plane $M^2_\kappa$. Ma's result raises the question of what the sharp
threshold is when the curvature bound $\kappa$ is not zero, and how it depends
on $\kappa$ and on the size of the set. This paper answers this question in
several cases.

\paragraph{Positive curvature.} Let $C$ be a closed convex subset of a
complete $\CAT(\kappa)$ space, $\kappa>0$, contained in a closed ball of radius
$\rho$ with $R=\sqrt\kappa\,\rho<\pi/2$. We lift the problem to the Euclidean
cone over the space, which is $\CAT(0)$ by Berestovskii's theorem, to a
bounded closed convex region of the cone containing a copy of the set, and
apply Ma's
theorem there. This gives (Theorem~\ref{thm:main}) a common fixed point for
every semigroup action with a left invariant mean and uniform Lipschitz bound
\[
   L<\frac{\pi}{2}\cos R ,
\]
together with an orbit error bound and a H\"older retraction onto the fixed
point set (Corollary~\ref{cor:holder}). On the other hand, a spherical version
of Baillon's map on the round cap of angular radius $R$ in the sphere of
$\ell^2$ is fixed-point-free with uniform constant
$\frac\pi2\frac{\sin R}{R}$ (Proposition~\ref{prop:capmap}). By flattening
the cap onto a Hilbert ball with the logarithm map at its centre, we show that
this is the exact threshold for round caps (Theorem~\ref{thm:roundcap}). Hence the universal threshold $\Lambda(R)$ for
this class satisfies (Theorem~\ref{thm:bounds})
\[
  \frac{\pi}{2}\cos R\;\le\;\Lambda(R)\;\le\;\frac{\pi}{2}\,\frac{\sin R}{R},
\]
both bounds tending to $\pi/2$ as $R\to0$. Thus positive curvature strictly
lowers the threshold, by an amount that depends only on $\sqrt\kappa\,\rho$. We
also identify the barycenter used in the lift with an intrinsic
\emph{cosine barycenter} in $X$ and prove a multiplicative variance
inequality $\mu_x\cos d(x,y)\le\sigma\cos d(\beta,y)$, a spherical analogue of
the parallel axis identity (Proposition~\ref{prop:cosbary}).

\paragraph{Negative curvature.} For $\kappa<0$ no size restriction is needed
for existence: every $\CAT(\kappa)$ space is $\CAT(0)$, and Ma's theorem gives
the threshold $\pi/2$ on every bounded closed convex set. One might expect
negative curvature to raise it, possibly up to $2$, the Lif\v{s}ic
characteristic of $\mathbb R$-trees, as $\kappa\to-\infty$. We show that this
does not happen. A hyperbolic version of Baillon's map on the ball of radius
$R$ in the infinite-dimensional hyperbolic space $\mathbb H^\infty$ has uniform
constant $\frac\pi2\frac{\sinh R}{R}$ (Proposition~\ref{prop:hyp}), and a
localization lemma based on metric projections (Lemma~\ref{lem:local}) lets
small balls of this kind act inside any larger set that contains them. As a
consequence (Theorem~\ref{thm:neg}, Corollary~\ref{cor:diam1}), for every
fixed $\kappa<0$ the threshold is exactly $\pi/2$: on the class of all bounded
closed convex subsets of complete $\CAT(\kappa)$ spaces, on every ball of
$\mathbb H^\infty_\kappa$ whatever its radius, and on spaces normalized to
have diameter $1$. The reason is that small balls are almost flat, while the
fixed point problem always contains its own small-scale version. In
particular, no bound depending only on $\kappa$ can exceed $\pi/2$. We explain
how this relates to the Lif\v{s}ic characteristic of $\CAT(\kappa)$ spaces
(Remark~\ref{rem:lif}): the value
$\operatorname{arccosh}(\cosh^2\sqrt{-\kappa})/\sqrt{-\kappa}$ computed
in~\cite[Prop.~6.1]{efl} is the regularity of balls at the unit scale. At
scale $r$ the same configuration gives
$\operatorname{arccosh}(\cosh^2(\sqrt{-\kappa}\,r))/(\sqrt{-\kappa}\,r)$, which
tends to $\sqrt2$ as $r\to0$. Hence the scale-uniform characteristic is
$\sqrt2$, and the fixed point consequence~\cite[Thm.~6.4]{efl} holds for
$-1.797\lesssim\kappa<0$, as a consequence of Ma's theorem, but not for more
negative $\kappa$. What the computation does yield is a localization
result, which we prove in Section~\ref{sec:local} through a hyperbolic form of
Lif\v{s}ic's inequality, $\cosh d(y,T^jy)\le\cosh(Lr)/\cosh r$ for the
asymptotic center $y$ of an orbit of asymptotic radius $r$
(Proposition~\ref{prop:hlif}). If $L<c(\sqrt{-\kappa}\,r_0)$ then some point
has all its iterates within distance $r_0$ (Theorem~\ref{thm:localize}). Hence
every uniformly $L$-Lipschitzian map with $L<2$ has points of displacement at
most $s_L/\sqrt{-\kappa}$, a scale that depends only on $L$ and $\kappa$ and
tends to $0$ as $\kappa\to-\infty$ (Corollary~\ref{cor:approx}).

\paragraph{Finite dimension and $\mathbb R$-trees.} The obstruction above is
infinite-dimensional. In the model spaces $M^n_\kappa$, $n<\infty$, bounded
closed convex sets are compact, so every continuous self-map has a
fixed point (Remark~\ref{rem:finite}). The same is true on bounded
closed convex subsets of complete $\mathbb R$-trees, which are $\CAT(\kappa)$
for every $\kappa$. We give a short self-contained proof by an order argument
(Theorem~\ref{thm:tree}); this fact is known, see~\cite{kirk,ek} and the remark in~\cite[p.~6]{dks}.
In both cases there is no threshold at all, in contrast with the value $2$
that the Lif\v{s}ic method yields for trees. What distinguishes trees from
general $\CAT(\kappa)$ spaces is not the curvature bound but the absence of
almost flat pieces at small scales.

\paragraph{Further consequences.} The cone lift is a general transfer
principle (Proposition~\ref{prop:transfer}): it carries to $\CAT(\kappa)$,
$\kappa>0$, the $\CAT(0)$ theorems of Esp\'inola and Huczek for semigroups with
amenable subspaces or left reversible semigroups~\cite{eh}, and of
Esp\'inola, Jap\'on and Souza for orbit Lipschitzian maps~\cite{ejs}, with the
constant $\sqrt2$ replaced by $\sqrt2\cos R$ (Corollary~\ref{cor:transfer}). We show that the
Lif\v{s}ic characteristic of a complete $\CAT(0)$ space is $2$ for
$\mathbb R$-trees and $\sqrt2$ in all other cases (Theorem~\ref{thm:lifchar}),
which settles the conjecture of Dhompongsa, Kirk and Sims~\cite[Remark~1]{dks}
in the negative. We extend the localization results to orbit Lipschitzian maps
with one bounded orbit (Proposition~\ref{prop:orbitloc}) and to left reversible
semigroups (Proposition~\ref{prop:leftrev}), and show that $\sqrt2$ is sharp for
orbit Lipschitzian maps in Hilbert space (Example~\ref{ex:orbit}). The error
bound of Ma's theorem can be replaced, for $\kappa<0$, by
$\dist(x,F)\le\delta(x)+C(L)/\sqrt{-\kappa}$, with the optimal coefficient $1$
in front of the displacement (Proposition~\ref{prop:tworegime}). On
$\mathbb R$-trees, a change of metric makes every uniformly Lipschitzian
semigroup nonexpansive; as a consequence the common fixed point set is always
convex, and groups with a bounded orbit have a common fixed point, for every
Lipschitz constant (Theorem~\ref{thm:treesemigroup}). This compares with the
H\"older retractions for $L<\sqrt2$ in hyperconvex spaces~\cite{ww}.

\medskip
Section~\ref{sec:prelim} collects the preliminaries on $\CAT(\kappa)$ spaces,
uniformly Lipschitzian semigroup actions, means and the Lif\v{s}ic
characteristic. Section~\ref{sec:statements} treats positive curvature: the
lift to the Euclidean cone, the main theorem and its consequences.
Section~\ref{sec:transfer} lifts further $\CAT(0)$ results,
Section~\ref{sec:caps} treats round caps, Section~\ref{sec:neg} treats negative curvature and $\mathbb R$-trees, and Section~\ref{sec:cosbary} discusses cosine
barycenters.

\section{Preliminaries}\label{sec:prelim}

We collect the notions used throughout. Standard references are~\cite{bh} for
spaces of bounded curvature and~\cite{gkbook} for metric fixed point theory.

\subsection{Geodesic spaces and model spaces}
A \emph{geodesic} joining $x$ and $y$ in a metric space $(X,d)$ is an isometric
map $c:[0,\ell]\to X$ with $c(0)=x$, $c(\ell)=y$, $\ell=d(x,y)$; its image is a
geodesic segment, denoted $[x,y]$ when it is unique. For $D>0$, $X$ is
\emph{$D$-geodesic} (resp.\ \emph{$D$-uniquely geodesic}) if every two points at
distance less than $D$ are joined by a geodesic (resp.\ by exactly one). A subset
$C$ is \emph{convex} if it contains every geodesic segment joining two of its
points; see~\cite[Ch.~I.1]{bh}. For $C\subset X$ and $x\in X$ we write
$D(x,C)=\sup_{y\in C}d(x,y)$, as in~\cite[\S2]{efl}.

For $\kappa\in\mathbb R$ the \emph{model plane} $M^2_\kappa$ is the Euclidean
plane if $\kappa=0$, the round sphere $\mathbb S^2$ with distances multiplied
by $1/\sqrt\kappa$ if $\kappa>0$, and the hyperbolic plane $\mathbb H^2$ with
distances multiplied by $1/\sqrt{-\kappa}$ if $\kappa<0$. Its diameter is
$D_\kappa=\pi/\sqrt\kappa$ for $\kappa>0$ and $D_\kappa=\infty$ for $\kappa\le0$.
The same rescaling of the unit sphere and of the hyperboloid model of real
$\ell^2$ gives the infinite-dimensional model spaces $M^\infty_\kappa$; we write
$\mathbb H^\infty_\kappa$ when $\kappa<0$. The spherical and hyperbolic laws of
cosines,
\[
  \cos c=\cos a\cos b+\sin a\sin b\cos\gamma,\qquad
  \cosh c=\cosh a\cosh b-\sinh a\sinh b\cos\gamma,
\]
for a triangle of curvature $1$, resp.\ $-1$, with sides $a,b$ enclosing the
angle $\gamma$ and opposite side $c$, are used repeatedly. The finite-dimensional
model spaces, their geodesics and these laws of cosines are treated
in~\cite[Ch.~I.2]{bh}.

\subsection{\texorpdfstring{$\CAT(\kappa)$}{CAT(κ)} spaces}\label{sec:catk}
A geodesic triangle $\Delta=\Delta(x_1,x_2,x_3)$ in $X$ consists of three
points and three geodesic segments joining them. A \emph{comparison triangle}
is a triangle $\bar\Delta$ in $M^2_\kappa$ with the same side lengths; it exists
when the perimeter is less than $2D_\kappa$. Each $p\in\Delta$ has a
comparison point $\bar p\in\bar\Delta$ on the corresponding side at the same
distances from its endpoints.

\begin{definition}
A metric space $X$ is a \emph{$\CAT(\kappa)$ space} if it is $D_\kappa$-geodesic
and every geodesic triangle of perimeter less than $2D_\kappa$ satisfies the
$\CAT(\kappa)$ inequality: $d(p,q)\le d(\bar p,\bar q)$ for all $p,q\in\Delta$.
\end{definition}

The definition and the following standard facts are in~\cite{bh}: (i)--(iv)
in Chapter~II.1, on the basic properties of $\CAT(\kappa)$ spaces, and (v) in
Chapter~II.2, on convexity and projections in $\CAT(0)$ spaces.
\begin{enumerate}
\item[(i)] A $\CAT(\kappa)$ space is $\CAT(\kappa')$ for every $\kappa'\ge\kappa$.
In particular, for $\kappa\le0$ every $\CAT(\kappa)$ space is $\CAT(0)$.
\item[(ii)] A $\CAT(\kappa)$ space is $D_\kappa$-uniquely geodesic, and closed
balls of radius less than $D_\kappa/2$ are convex.
\item[(iii)] Multiplying the distance of a $\CAT(\kappa)$ space by $\lambda>0$
gives a $\CAT(\kappa/\lambda^2)$ space. The Lipschitz constant of any map, and
hence the uniform Lipschitz constant $\sup_n\Lip(T^n)$, is the same for $d$ and
$\lambda d$, while radii and distances are multiplied by $\lambda$. This is why we
may normalize $\kappa=\pm1$ in proofs, and why thresholds depend only on
$R=\sqrt{|\kappa|}\,\rho$.
\item[(iv)] A geodesic space $X$ is $\CAT(0)$ if and only if, for all
$x,y,z\in X$ and the point $m_t\in[y,z]$ with $d(y,m_t)=t\,d(y,z)$,
\[
  d(x,m_t)^2\le(1-t)\,d(x,y)^2+t\,d(x,z)^2-t(1-t)\,d(y,z)^2 .
\]
This is the extended form of the CN inequality of Bruhat and Tits, which is the
case $t=1/2$.
\item[(v)] If $X$ is a complete $\CAT(0)$ space and $C\subset X$ is nonempty,
closed and convex, every $x\in X$ has a unique nearest point $\pi_C(x)\in C$.
The map $\pi_C$ is a nonexpansive retraction onto $C$, and the Alexandrov angle
at $\pi_C(x)$ between $x$ and any $y\in C$ is at least $\pi/2$.
\end{enumerate}
An \emph{$\mathbb R$-tree} is a uniquely geodesic metric space in which
$[y,x]\cap[x,z]=\{x\}$ implies $[y,x]\cup[x,z]=[y,z]$. Complete $\mathbb R$-trees
are $\CAT(\kappa)$ for every $\kappa$, and a metric space that is $\CAT(\kappa)$
for every $\kappa$ is an $\mathbb R$-tree~\cite[Ex.~II.1.15(5)]{bh}; in fact
$\CAT(\kappa)$ for all $\kappa<0$ already characterizes $\mathbb R$-trees~\cite[Prop.~2.1]{dks}.

\subsection{Uniformly Lipschitzian maps and semigroup actions}\label{sec:actions}
A map $T:C\to C$ is \emph{uniformly $L$-Lipschitzian} if
$d(T^nx,T^ny)\le L\,d(x,y)$ for all $x,y\in C$ and $n\ge1$, i.e.\
$\sup_{n\ge1}\Lip(T^n)\le L$. It is \emph{orbit uniformly $L$-Lipschitzian}~\cite{ejs} if
$d(T^nx,T^ny)\le L\,D(x,o(y))$ for all $x,y$ and $n\ge1$, where
$o(y)=\{y,Ty,T^2y,\dots\}$; uniformly $L$-Lipschitzian maps are orbit uniformly
$L$-Lipschitzian, but orbit uniformly Lipschitzian maps need not be continuous
(see~\cite[\S3]{ejs} for these notions and examples).

Let $S$ be a semigroup. An \emph{action} of $S$ on $C$ is a family
$(T_s)_{s\in S}$ of self-maps with $T_sT_t=T_{st}$. It is \emph{uniformly
$L$-Lipschitzian} if $\Lip(T_s)\le L$ for all $s$, and
$F=\bigcap_s\operatorname{Fix}T_s$ denotes its common fixed point set. The powers of a single
map give the action of $\mathbb N_+=\{1,2,\dots\}$, and in that case the
definition reduces to the previous one. Semigroup actions of uniformly
Lipschitzian maps were studied in Hilbert spaces by Downing and Ray~\cite{dr}
and by Wi\'snicki~\cite{wisnicki}, and in $\CAT(0)$ spaces by Esp\'inola and
Huczek~\cite{eh} and by Ma~\cite{ma}.

Two structural conditions on $S$ appear below; we follow~\cite[\S2]{eh}
and~\cite{bjm}. The semigroup $S$ is \emph{semitopological} if it carries a
Hausdorff topology for which the translations $t\mapsto st$ and $t\mapsto ts$
are continuous for every $s\in S$; every semigroup is semitopological with the
discrete topology. A \emph{right ideal} is a subset $I\subset S$ with
$IS\subset I$; the closure of a right ideal is again a right ideal, by
continuity of right translations. $S$ is \emph{left reversible} if any two
closed right ideals have nonempty intersection, i.e.\
$\overline{aS}\cap\overline{bS}\ne\emptyset$ for all $a,b\in S$. Then the
relation $a\preceq b$ iff $\{a\}\cup\overline{aS}\supset\{b\}\cup\overline{bS}$ is
a preorder for which $S$ is directed, so that $(T_sx)_{s\in S}$ is a net and
limits along $S$ make sense~\cite[\S2]{eh}. Commutative semigroups and groups
are left reversible, since $ab\in aS\cap bS$ in the first case and $aS=S$ in the
second. For discrete semigroups, left amenability (Section~\ref{sec:means})
implies left reversibility, while in general the two conditions are
independent; see~\cite[\S\S3--4]{eh} and the references there.

\subsection{Means}\label{sec:means}
A \emph{mean} on a set $D$ is a positive linear functional $\mu$ on the Banach
space $\ell^\infty(D)$ of bounded real functions with $\mu(1)=1$. Equivalently,
$\inf f\le\mu(f)\le\sup f$ for all $f\in\ell^\infty(D)$; in particular
$\|\mu\|=1$ and $\mu$ is monotone. We write $\mu_xf(x)$ for $\mu(f)$ to indicate
the variable. Point evaluations $f\mapsto f(x_0)$ are means, and so are their
convex combinations, so means always exist. We denote by $\mathcal M(D)$ the set
of means on $D$. It is convex and weak$^*$ closed in the unit ball of
$\ell^\infty(D)^*$, hence weak$^*$ compact by the Banach--Alaoglu theorem.

The existence question concerns \emph{invariant} means. A mean $M$ on
$\ell^\infty(S)$ is \emph{left invariant} if $M_tf(st)=M_tf(t)$ for all $s\in S$
and $f\in\ell^\infty(S)$, and $S$ is then called \emph{left amenable}. On
$S=\mathbb N_+$ a shift-invariant mean, $M_nf(n+1)=M_nf(n)$, is a \emph{Banach
limit}.

\begin{lemma}\label{lem:banachlimit}
\begin{enumerate}
\item[(a)] Banach limits exist. Every Banach limit $M$ satisfies
$\liminf_nf(n)\le M_nf(n)\le\limsup_nf(n)$; in particular $M_nf(n)=\lim_nf(n)$
when the limit exists.
\item[(b)] Every commutative semigroup is left amenable.
\end{enumerate}
\end{lemma}

\begin{proof}
(a) The Ces\`aro averages $\varphi_N(f)=\frac1N\sum_{n=1}^Nf(n)$ are means. Let
$M$ be a weak$^*$ cluster point of $(\varphi_N)$ in $\mathcal M(\mathbb N_+)$.
For fixed $f$,
$|\varphi_N(f(\cdot+1))-\varphi_N(f)|=|f(N+1)-f(1)|/N\le2\|f\|_\infty/N\to0$,
and evaluation at a fixed $f$ is weak$^*$ continuous, so
$M_nf(n+1)=M_nf(n)$. By shift invariance $M$ only depends on the tails of $f$,
and positivity gives $\inf_{n\ge k}f(n)\le M(f)\le\sup_{n\ge k}f(n)$ for every
$k$.

(b) For $s\in S$ the map $\Gamma_s(\mu)=\mu\circ l_s$, where
$(l_sf)(t)=f(st)$, sends $\mathcal M(S)$ into itself, is affine and weak$^*$
continuous, and $\Gamma_s\Gamma_{s'}=\Gamma_{ss'}=\Gamma_{s's}=\Gamma_{s'}\Gamma_s$ since $S$ is
commutative. By the Markov--Kakutani fixed point theorem the commuting family
$(\Gamma_s)_{s\in S}$ has a common fixed point in the compact convex set
$\mathcal M(S)$, which is a left invariant mean.
\end{proof}

Thus single maps ($S=\mathbb N_+$) and commuting families always have the
required means. Left amenability is a genuine restriction in general: for
instance the free group on two generators is not amenable. Amenable
semigroups were introduced by Day~\cite{day}; see~\cite{bjm} for a systematic
treatment. One may also ask for invariance only on a closed subspace
$Y\subset\ell^\infty(S)$ containing the constants and invariant under left and
right translations, i.e.\ for a mean on $Y$ with $M_tf(st)=M_tf(t)$ for
$f\in Y$; such $Y$ is called \emph{left amenable}~\cite[Def.~3.5]{eh}. A typical
choice for a semitopological semigroup is the space of bounded right
uniformly continuous functions.

Invariant means on $S$ produce invariant means on the space on which $S$ acts.
Given an action $(T_s)_{s\in S}$ on $C$, a left invariant mean $M$ on
$\ell^\infty(S)$ and $x_0\in C$, put
\[
  \mu(f)=M_tf(T_tx_0)\qquad(f\in\ell^\infty(C)).
\]
This is a mean on $C$, and it is \emph{invariant}: for $s\in S$, with
$g(t)=f(T_tx_0)$,
\[
  \mu(f\circ T_s)=M_tf(T_sT_tx_0)=M_tf(T_{st}x_0)=M_tg(st)=M_tg(t)=\mu(f).
\]
For a single map and a Banach limit, $\mu(f)=M_nf(T^nx_0)$ is an asymptotic
average of $f$ along the orbit of $x_0$, and by (a) it only sees the tail of
the orbit. These orbit means are the starting point of the variance reduction
of~\cite{ma,tingley}, on which Theorem~\ref{thm:main} rests; they also appear
in the error bound of Theorem~\ref{thm:main}, in the cosine barycenters of
Proposition~\ref{prop:cosbary}, and in Remark~\ref{rem:retraction}.

\subsection{Barycenters and asymptotic centers in \texorpdfstring{$\CAT(0)$}{CAT(0)} spaces}\label{sec:bary}
Let $X$ be a complete $\CAT(0)$ space and $C\subset X$ bounded. For a mean $\mu$ on
$C$ the function $E(y)=\mu_xd(x,y)^2$ has a unique minimizer $b_\mu$, the
\emph{barycenter} of $\mu$, and with $r_\mu^2=E(b_\mu)$,
\[
   E(y)\ge r_\mu^2+d(b_\mu,y)^2\qquad(y\in X)
\]
(see~\cite[\S5]{ma}). In a Hilbert space this is an identity, and $b_\mu$ is the
point with $\langle b_\mu,h\rangle=\mu_x\langle x,h\rangle$.
For a bounded sequence $(w_n)$ in a closed convex $C\subset X$, the function
$y\mapsto\limsup_nd(y,w_n)$ has a unique minimizer in $C$, the
\emph{asymptotic center} of $(w_n)$, and its minimum is the
\emph{asymptotic radius}~\cite{dks}.

\subsection{The Lif\v{s}ic characteristic}
Balls in a metric space $X$ are \emph{$c$-regular} ($c\ge1$) if for every $k<c$
there are $\mu,\alpha\in(0,1)$ such that for all $x,y\in X$ and $r>0$ with
$d(x,y)\ge(1-\mu)r$ there is $z\in X$ with
\[
  B\bigl(x,(1+\mu)r\bigr)\cap B\bigl(y,k(1+\mu)r\bigr)\subset B(z,\alpha r).
\]
The \emph{Lif\v{s}ic characteristic} $\varkappa(X)$ is the supremum of such $c$.
Lif\v{s}ic's theorem~\cite{lif} (see also~\cite[Ch.~16]{gkbook}) states that a uniformly $L$-Lipschitzian
self-map of a bounded complete metric space $X$ with $L<\varkappa(X)$ has a fixed
point. For complete $\CAT(0)$ spaces $\varkappa(X)\ge\sqrt2$, with equality for
Hilbert spaces and $\varkappa(X)=2$ for $\mathbb R$-trees~\cite[Thm.~3.1]{dks}.
Note that the condition is required at every scale $r>0$.

\section{Positive curvature: the lift to the Euclidean cone}\label{sec:statements}

This section contains the main result for $\kappa>0$. We first fix the setting,
then prove the lemmas on the Euclidean cone and on the lifted domain, then the
main theorem, and finally its consequences.

Throughout this section, Section~\ref{sec:transfer} and
Section~\ref{sec:cosbary}, $\kappa>0$, $X$ is a complete $\CAT(\kappa)$ space
and $C\subset X$ is nonempty, closed and convex with
$C\subset\overline B(p,\rho)$ for some $p\in X$, where
\[
   R:=\sqrt{\kappa}\,\rho<\pi/2 .
\]
In particular $\operatorname{diam}C\le 2\rho<\pi/\sqrt\kappa$, so by fact~(ii) of
Section~\ref{sec:catk} geodesics between points of $C$ are unique and lie in $C$.
Semigroup actions $(T_s)_{s\in S}$, left invariant means $M$ and the common
fixed point set $F$ are as in Sections~\ref{sec:actions} and~\ref{sec:means}.

Theorem~\ref{thm:main}, the main result of this section, is the positive curvature counterpart of the
recent sharp results in Hilbert and $\CAT(0)$ spaces. In Hilbert space the
threshold for uniformly Lipschitzian maps rose from the Goebel--Kirk
bound~\cite{gk} to Lif\v{s}ic's $\sqrt2$~\cite{lif}, and was shown to be exactly
$\pi/2$ by Ma~\cite{ma} and by D.~and M.~Tingley~\cite{tingley}, Baillon's
example~\cite{baillon} giving sharpness. In complete $\CAT(0)$ spaces,
Dhompongsa, Kirk and Sims obtained $\sqrt2$ through the Lif\v{s}ic
characteristic~\cite{dks}, Esp\'inola and Huczek extended it to semigroup
actions with structure on the set of fixed points~\cite{eh}, and Ma reached
$\pi/2$ for actions of left amenable semigroups, with an error bound and a
H\"older retraction~\cite{ma}. For $\CAT(\kappa)$ spaces with $\kappa>0$ and
diameter less than $\pi/(2\sqrt\kappa)$, Esp\'inola and Fern\'andez-Le\'on
proved fixed point theorems for nonexpansive maps and, via property (P) of Lim
and Xu, for uniformly Lipschitzian maps with a constant governed by the normal
structure coefficient~\cite[Thms.~6.6--6.7]{efl}. Theorem~\ref{thm:main} gives,
in this positively curved setting, a constant $\frac\pi2\cos R$ that tends to
Ma's value $\pi/2$ as the curvature radius $R=\sqrt\kappa\,\rho$ tends to $0$,
for the same class of semigroup actions and with the same kind of error bound.
It cannot exceed $\frac\pi2\frac{\sin R}{R}$, the exact threshold on round caps
(Theorem~\ref{thm:bounds}).

\subsection{The Euclidean cone}\label{sec:cone}

By scaling we take $\kappa=1$ in all proofs; Lipschitz constants, $R$ and the
ratio $\dist(x,F)/d(T_sx,x)$ are unchanged.

\begin{definition}[{\cite[Def.~I.5.6]{bh}}]\label{def:cone}
Let $(Y,d)$ be a metric space. The \emph{Euclidean cone} $C_0Y$ over $Y$ is the
quotient of $Y\times[0,\infty)$ by the equivalence relation that identifies all
points $(y,0)$, $y\in Y$, to a single point $O$, the \emph{vertex}. The class
of $(y,\lambda)$ is denoted $[y,\lambda]$ (written $\lambda y$ in~\cite{bh}), and
the distance is
\[
   \bigl|[x,\lambda]-[y,\mu]\bigr|^2=\lambda^2+\mu^2-2\lambda\mu\cos\bigl(\min\{d(x,y),\pi\}\bigr).
\]
\end{definition}

This is the case $\kappa=0$ of the $\kappa$-cones $C_\kappa Y$
of~\cite[Def.~I.5.6]{bh}, and the formula is the Euclidean law of cosines with
angle $\min\{d(x,y),\pi\}$; that it defines a metric is~\cite[Prop.~I.5.9(1)]{bh}.
Thus the cone over two points at distance $\theta<\pi$ is a Euclidean sector of
angle $\theta$, with $[y,\lambda]$ at distance $\lambda$ from the vertex, and the
cone over the unit sphere $\mathbb S^{n-1}$ is $\mathbb E^n$~\cite[Prop.~I.5.8]{bh};
in the same way the cone over the unit sphere of a real Hilbert space $H$ is $H$
itself, via $[y,\lambda]\mapsto\lambda y$. Below $Y=X$ is our $\CAT(1)$ space and
$\cone=C_0X$.

We use the following standard facts: $\cone$ is complete since $X$
is~\cite[Prop.~I.5.9(2)]{bh}; $\cone$ is $\CAT(0)$ because $X$ is $\CAT(1)$, by
Berestovskii's theorem~\cite[Thm.~II.3.14]{bh}; and if $\lambda,\mu>0$ and
$d(x,y)<\pi$, the geodesic between $[x,\lambda]$ and $[y,\mu]$ is the straight
segment in the flat sector spanned by the cone over the geodesic $[x,y]$ of
$X$~\cite[Prop.~I.5.10(1)]{bh}. Write $|v|=|v-O|$
for the radial coordinate, $\iota(x)=[x,1]$, and $P[x,\lambda]=x$ for the
radial projection on $\cone\setminus\{O\}$. Put
$\chord(x,y)=2\sin(d(x,y)/2)=|\iota x-\iota y|$ for $d(x,y)\le\pi$.

The lift works with three distances: the intrinsic distance $d$ of $X$, the
chord distance $\chord$ on the copy $\iota(X)$ of $X$ at height $1$, and the cone
distance between points at different heights. The next lemma collects the
elementary inequalities that compare them.

\begin{lemma}\label{lem:elem}
\begin{enumerate}
\item[(a)] If $v=[x,\lambda]$, $w=[y,\mu]$ with $\lambda,\mu>0$ and
$d(x,y)<\pi$, then $|v-w|^2=(\lambda-\mu)^2+\lambda\mu\,\chord(x,y)^2$,
so $\chord(x,y)\le|v-w|/\sqrt{\lambda\mu}$.
\item[(b)] If $0\le\delta\le\pi$, $0\le\delta'\le\min\{L\delta,\pi\}$ and
$L\ge1$, then $\sin(\delta'/2)\le L\sin(\delta/2)$.
\item[(c)] If $0\le\delta\le2R<\pi$, then
$\frac{\sin R}{R}\,\delta\le2\sin(\delta/2)\le\delta$.
\end{enumerate}
\end{lemma}

\begin{proof}
(a) is $1-\cos\delta=2\sin^2(\delta/2)$. For (b) put $u=\delta/2$.
If $Lu\le\pi/2$, monotonicity of $\sin$ and the decrease of $\sin t/t$ on
$(0,\pi]$ give $\sin(\delta'/2)\le\sin(Lu)\le L\sin u$. If $Lu>\pi/2$, we use Jordan's inequality $\sin u\ge 2u/\pi$ for
$0\le u\le\pi/2$, which holds because $\sin$ is concave on $[0,\pi/2]$ and
equals the chord $2u/\pi$ at the endpoints. Since $\pi/(2L)<u\le\pi/2$, it gives
$L\sin u\ge L\cdot 2u/\pi>1\ge\sin(\delta'/2)$. (c) follows from the
decrease of $\sin t/t$ on $(0,R]$.
\end{proof}

\subsection{The lifted domain and the lifted action}\label{sec:lifted}

Let $\operatorname{cone}(C)=\{[x,\lambda]:x\in C,\lambda>0\}$ and
$h[x,\lambda]=\lambda\cos d(x,p)$. Define
\[
   \hC=\bigl\{[x,\lambda]\in\operatorname{cone}(C):\ \lambda\le1,\
     h[x,\lambda]\ge\cos R\bigr\}.
\]

\begin{lemma}\label{lem:hatC}
$\hC$ is a nonempty bounded closed convex subset of $\cone$, hence a bounded
complete $\CAT(0)$ space. It contains $\iota(C)$, and $|v|\ge\cos R$ for every
$v\in\hC$.
\end{lemma}

\begin{proof}
For $x\in C$, $h(\iota x)=\cos d(x,p)\ge\cos R$, so $\iota(C)\subset\hC$.
If $v=[x,\lambda]\in\hC$ then $\lambda\ge\lambda\cos d(x,p)\ge\cos R$.

\emph{Convexity.} Let $\sigma(s)=[p,s]$, $s\ge0$, a geodesic ray in $\cone$.
For $v=[x,\lambda]$ with $d(x,p)\le\pi$,
\[
  |v-\sigma(s)|-s=\frac{\lambda^2-2\lambda s\cos d(x,p)}{|v-\sigma(s)|+s}
  \longrightarrow -h(v)\qquad(s\to\infty),
\]
and by the triangle inequality the left side is nonincreasing in $s$.
Hence, for $c\in\mathbb R$,
\[
  \{h\ge c\}=\bigcap_{\varepsilon>0}\ \bigcup_{s>|c|+\varepsilon}
       \overline B\bigl(\sigma(s),\,s-c+\varepsilon\bigr)\quad\text{(within the
       points with $d(x,p)\le\pi$)}.
\]
The balls in the union increase with $s$ (again by the triangle inequality),
and balls in a $\CAT(0)$ space are convex, so each union is convex and so is
the intersection.
The closed ball $\overline B(O,1)$ is convex. If $v=[x,\lambda]$,
$w=[y,\mu]\in\hC$, then $d(x,y)\le2R<\pi$, so the geodesic $[v,w]$ lies in the
cone over $[x,y]\subset C$; it stays in $\{h\ge\cos R\}$, so its radial
coordinate stays $\ge\cos R>0$ and it avoids $O$. Thus $[v,w]\subset\hC$.

\emph{Closedness.} If $v_k=[x_k,\lambda_k]\in\hC$ converge to $v=[x,\lambda]$,
then $\lambda=\lim\lambda_k\ge\cos R$. For large $k$ we have $d(x_k,x)<\pi$,
since otherwise $|v_k-v|=\lambda_k+\lambda\ge2\cos R$, and then
Lemma~\ref{lem:elem}(a) gives $\chord(x_k,x)\le|v_k-v|/\cos R\to0$; since $C$ is closed, $x\in C$. The
inequalities $\lambda\le1$, $h(v)\ge\cos R$ pass to the limit.
\end{proof}

\begin{lemma}\label{lem:lift}
Let $(T_s)_{s\in S}$ be an action of a semigroup $S$ on $C$ with
$\Lip(T_s)\le L$ for all $s$, where $L\ge1$, and let
$F=\bigcap_s\operatorname{Fix}T_s$. For $s\in S$ put $\widehat T_s=\iota\circ T_s\circ P:\hC\to\iota(C)\subset\hC$.
Then $\widehat T_s\widehat T_t=\widehat T_{st}$,
$\Lip(\widehat T_s)\le L/\cos R$, and
$\bigcap_s\operatorname{Fix}\widehat T_s=\iota(F)$.
\end{lemma}

\begin{proof}
Since $P\iota=\mathrm{id}_C$, $\widehat T_s\widehat T_t=\iota T_sT_tP=\widehat T_{st}$.
Let $v,w\in\hC$, $y=Pv$, $z=Pw$. Then $d(y,z)\le2R<\pi$ and
$d(T_sy,T_sz)\le\min\{Ld(y,z),2R\}$. Lemma~\ref{lem:elem}(b) (recall $L\ge1$) and then (a) with
$\lambda,\mu\ge\cos R$ give
\[
  |\widehat T_sv-\widehat T_sw|=\chord(T_sy,T_sz)\le L\chord(y,z)
     \le\frac{L}{\cos R}\,|v-w| .
\]
A common fixed point $v$ of the $\widehat T_s$ lies in $\iota(C)$, so
$v=\iota x$ with $\iota T_sx=\iota x$, i.e.\ $x\in F$; the converse is clear.
\end{proof}

\subsection{The main theorem}\label{sec:proofs}

We now state the central result of this section, which shows that uniformly
Lipschitzian semigroup actions on $C$ with constant below $\frac\pi2\cos R$ have
a common fixed point, together with an estimate of the distance to the fixed
point set.

\begin{theorem}\label{thm:main}
Let $X$ be a complete $\CAT(\kappa)$ space, $\kappa>0$, and $C\subset X$ a
nonempty closed convex set contained in a closed ball of radius $\rho$, with
$R=\sqrt\kappa\,\rho<\pi/2$. Let $S$ be a semigroup with a left invariant mean
$M$ on $\ell^\infty(S)$, and let $(T_s)_{s\in S}$ be a family of self-maps of $C$
with $T_sT_t=T_{st}$ for all $s,t\in S$ and
\[
   \Lip(T_s)\le L\quad(s\in S),\qquad\text{where }1\le L<\frac{\pi}{2}\cos R .
\]
Then the common fixed point set $F=\bigcap_{s\in S}\operatorname{Fix}T_s$ is
nonempty. Moreover, with
$q=\frac{2L}{\pi\cos R}<1$, every $x\in C$ satisfies
\[
  \dist(x,F)\le \frac{R}{\sin R}\,
   \frac{\bigl(M_s\,d(T_sx,x)^2\bigr)^{1/2}}{\sqrt{1-q^2}} .
\]
\end{theorem}

\begin{proof}
By Lemmas~\ref{lem:hatC} and~\ref{lem:lift}, the action
$s\mapsto\widehat T_s$ on the bounded complete $\CAT(0)$ space $\hC$ has
uniform Lipschitz bound $\widehat L=L/\cos R$, and $1\le \widehat L<\pi/2$ by hypothesis.
Ma's Theorem~4~\cite{ma} yields a common fixed point of the $\widehat T_s$,
hence $F\ne\emptyset$ by Lemma~\ref{lem:lift}, and for $x\in C$
\[
  \dist_{\cone}(\iota x,\iota F)\le
  \frac{\bigl(M_s|\widehat T_s\iota x-\iota x|^2\bigr)^{1/2}}{\sqrt{1-q^2}}
  =\frac{\bigl(M_s\chord(T_sx,x)^2\bigr)^{1/2}}{\sqrt{1-q^2}}.
\]
By Lemma~\ref{lem:elem}(c), $\chord(T_sx,x)\le d(T_sx,x)$ and
$\chord(x,f)\ge\frac{\sin R}{R}d(x,f)$ for $f\in F$, which gives the estimate.
\end{proof}

We next give some consequences of Theorem~\ref{thm:main}. The first is its
specialization to a single map, the case most often considered in the
literature. The second shows that, as in Ma's $\CAT(0)$ theorem, the fixed point
set is not only nonempty but a H\"older continuous retract of $C$. Finally, we
compare the constant $\frac\pi2\cos R$ with what is possible: we define the
universal threshold $\Lambda(R)$ and show that Theorem~\ref{thm:main} bounds it
from below, while the spherical Baillon map of Section~\ref{sec:caps} bounds it
from above.

\begin{corollary}\label{cor:single}
If $T:C\to C$ satisfies $\sup_{n\ge1}\Lip(T^n)<\frac{\pi}{2}\cos R$, then
$T$ has a fixed point.
\end{corollary}

\begin{proof}
If $\sup_n\Lip(T^n)<1$, then $T$ is a contraction of the complete space $C$
and has a fixed point by Banach's theorem. Otherwise
$1\le L:=\sup_n\Lip(T^n)<\frac\pi2\cos R$; take $S=\mathbb N_+$, $T_n=T^n$, and a
Banach limit $M$, which exists by Lemma~\ref{lem:banachlimit}(a), and apply
Theorem~\ref{thm:main}.
\end{proof}

\begin{corollary}\label{cor:holder}
Under the hypotheses of Theorem~\ref{thm:main} there are a retraction
$\mathcal R:C\to F$ and constants $0<\theta\le1$, $A<\infty$, depending
only on $L$ and $R$, with
$d(\mathcal Rx,\mathcal Ry)\le A\,\kappa^{-(1-\theta)/2}\,d(x,y)^{\theta}$. If $M$ is also right invariant then
$\mathcal RT_s=\mathcal R$ for all $s$; in particular $\mathcal RT=\mathcal R$
for the powers of a single map.
\end{corollary}

\begin{proof}
Ma's Theorem~6~\cite{ma} applied to $(\widehat T_s)$ on $\hC$ gives a retraction
$\widehat{\mathcal R}:\hC\to\iota(F)$ with
$|\widehat{\mathcal R}v-\widehat{\mathcal R}w|\le
\widehat A\operatorname{diam}(\hC)^{1-\theta}|v-w|^\theta$, where
$\widehat A,\theta$ depend only on $\widehat L=L/\cos R$, and
$\widehat{\mathcal R}\widehat T_s=\widehat{\mathcal R}$ when $M$ is right
invariant. Set $\mathcal R=P\widehat{\mathcal R}\iota$. It maps $C$ onto $F$
and fixes $F$. By Lemma~\ref{lem:elem}(c), with $\operatorname{diam}\hC\le2$,
\[
 d(\mathcal Rx,\mathcal Ry)\le\frac{R}{\sin R}\chord(\mathcal Rx,\mathcal Ry)
 \le\frac{R}{\sin R}\,\widehat A\,2^{1-\theta}\,d(x,y)^\theta .
\]
Finally $\mathcal RT_s=P\widehat{\mathcal R}\iota T_s
=P\widehat{\mathcal R}\widehat T_s\iota=\mathcal R$.
\end{proof}

For $0<R<\pi/2$ let $\Lambda(R)$ be the supremum of those $L$ such that, for
every complete $\CAT(\kappa)$ space $X$ (any $\kappa>0$) and every $C$ as
above with $\sqrt\kappa\rho\le R$, every $T:C\to C$ with
$\sup_n\Lip(T^n)<L$ has a fixed point. By scaling, $\Lambda$ depends only on
$R$.

The next theorem locates this universal threshold. Corollary~\ref{cor:single}
says that $\Lambda(R)$ is at least $\frac\pi2\cos R$. In the other direction, a
spherical version of Baillon's map on a round cap, constructed in
Proposition~\ref{prop:capmap} of Section~\ref{sec:caps}, shows that $\Lambda(R)$
cannot exceed $\frac\pi2\frac{\sin R}{R}$, and on round caps this value is
exactly the threshold (Theorem~\ref{thm:roundcap}). Thus the theorem brackets $\Lambda(R)$ between two explicit functions
of $R$, both tending to Ma's value $\pi/2$ as $R\to0$.

\begin{theorem}\label{thm:bounds}
For $0<R<\pi/2$,
\[
   \frac{\pi}{2}\cos R\;\le\;\Lambda(R)\;\le\;\frac{\pi}{2}\,\frac{\sin R}{R}.
\]
The upper bound is the exact threshold for the full round cap of angular
radius $R$ in the sphere of real $\ell^2$.
\end{theorem}

\begin{proof}
The lower bound is Corollary~\ref{cor:single}. The cap $K_R$ of
Section~\ref{sec:caps} is a closed convex subset of the complete $\CAT(1)$
space $S(\ell^2)$ contained in $\overline B(p,R)$, and by
Proposition~\ref{prop:capmap} it carries a fixed-point-free map with
$\Lip(T^n)=\frac{\pi}{2}\frac{\sin R}{R}$ for all $n$. The last sentence is
Theorem~\ref{thm:roundcap}.
\end{proof}

\begin{remark}\label{rem:nonexp}
The hypothesis of Theorem~\ref{thm:main} can only hold when
$\frac\pi2\cos R>1$, i.e.\ $R<\arccos(2/\pi)\approx0.881$. On the other hand
$\Lambda(R)\ge1$ for every $R$, trivially: if $\sup_n\Lip(T^n)<1$, then $T$ is a
contraction of the complete space $C$ and Banach's theorem applies. Hence
$\Lambda(R)\ge\max\{1,\frac\pi2\cos R\}$. For nonexpansive maps on
$\CAT(\kappa)$ sets of small enough radius, fixed point theorems are known by
other means; see~\cite{efl}.
\end{remark}

\begin{remark}[The gap in Theorem~\ref{thm:bounds}]\label{rem:gap}
Since $\tan R>R$ on $(0,\pi/2)$, we have $\cos R<\frac{\sin R}{R}$, so the two
bounds differ and Theorem~\ref{thm:bounds} leaves a gap. Its size depends on
the scale.
\begin{enumerate}
\item[(a)] \emph{As $R\to0$ the lower bound is asymptotically optimal to first
order.} Both bounds tend to Ma's value $\pi/2$, and their ratio
$\cos R\big/\frac{\sin R}{R}=\frac{R}{\tan R}=1-\frac{R^2}{3}+O(R^4)$ tends to $1$.
\item[(b)] \emph{Away from $0$ the gap is large.} As $R\to\pi/2$ the lower bound
tends to $0$, while the upper bound tends to $1$. The lower bound is informative
only while $\frac{\pi}{2}\cos R>1$, i.e.\ for $R<\arccos(2/\pi)\approx0.881$;
beyond that, fixed point results for nonexpansive maps~\cite{efl} give more.
\end{enumerate}
\end{remark}

\section{Lifting other \texorpdfstring{$\CAT(0)$}{CAT(0)} fixed point theorems to positive curvature}\label{sec:transfer}

The proof of Theorem~\ref{thm:main} uses only that the lifted action lives on
a bounded complete $\CAT(0)$ space and has controlled Lipschitz constants. The
same lift transfers other $\CAT(0)$ fixed point results, including those that need weaker
hypotheses on the semigroup or on the maps than Ma's theorem. We keep the
notation of Sections~\ref{sec:cone} and~\ref{sec:lifted}, with $\kappa=1$ after
scaling, $C\subset\overline B(p,R)$, $R<\pi/2$, and
$\widehat T_s=\iota\circ T_s\circ P:\hC\to\hC$. Recall that a self-map $T$ is
\emph{orbit uniformly $L$-Lipschitzian}~\cite{ejs} if
$d(T^nx,T^ny)\le L\,D(x,o(y))$ for all $x,y$ and $n\ge1$, where
$o(y)=\{y,Ty,T^2y,\ldots\}$ and $D(x,A)=\sup_{a\in A}d(x,a)$.

To apply a $\CAT(0)$ theorem to the lifted action we must check that its
hypotheses survive the lift, and to use its conclusion we must bring it back to
$C$. The next proposition does this once and for all: it lists the properties
of an action on $C$ that pass to $(\widehat T_s)$ on $\hC$ (the semigroup law,
Lipschitz and orbit Lipschitz bounds with the factor $1/\cos R$, continuity in
$s$, and membership of distance functions in a subalgebra of $\ell^\infty(S)$),
and shows that retractions onto the fixed point set come back to $C$. It is
then used in Corollary~\ref{cor:transfer} to obtain the positive curvature
versions of three $\CAT(0)$ theorems.

\begin{proposition}[Transfer principle]\label{prop:transfer}
\begin{enumerate}
\item[(a)] $\widehat T_s\widehat T_t=\widehat T_{st}$ and the common fixed points
of $(\widehat T_s)$ are $\iota(F)$.
\item[(b)] If $\Lip(T_s)\le L$ for all $s$, with $L\ge1$, then
$\Lip(\widehat T_s)\le L/\cos R$.
\item[(c)] If $T$ is orbit uniformly $L$-Lipschitzian, $L\ge1$, then
$\widehat T$ is orbit uniformly $(L/\cos R)$-Lipschitzian on $\hC$.
\item[(d)] If $S$ is a semitopological semigroup and $t\mapsto T_tx$ is
continuous for each $x$, then $t\mapsto\widehat T_tv$ is continuous for each
$v\in\hC$.
\item[(e)] Let $Y\subset\ell^\infty(S)$ be a closed subalgebra containing the
constants. If $t\mapsto d(T_tx,y)^2$ belongs to $Y$ for all $x,y\in C$, then
$t\mapsto|\widehat T_tv-w|^2$ belongs to $Y$ for all $v,w\in\hC$.
\item[(f)] If $\widehat{\mathcal R}:\hC\to\iota(F)$ is a continuous (resp.\
$\theta$-H\"older) retraction, then $P\widehat{\mathcal R}\iota:C\to F$ is a
continuous (resp.\ $\theta$-H\"older) retraction, and it commutes with $T_s$
whenever $\widehat{\mathcal R}$ commutes with $\widehat T_s$.
\end{enumerate}
\end{proposition}

\begin{proof}
(a) and (b) are Lemma~\ref{lem:lift}. For (c), let $v,w\in\hC$, $x=Pv$,
$y=Pw$. Since $\widehat T^mw=\iota T^my$ for $m\ge1$, we have $P(\widehat o(w))=o(y)$. By
Lemma~\ref{lem:elem}(a), $|v-u|\ge\cos R\,\chord(x,Pu)$ for $u\in\hC$, so
$\widehat D(v,\widehat o(w))\ge\cos R\,\sup_{z\in o(y)}\chord(x,z)$. Since
$\chord$ is an increasing function of $d$ on $[0,\pi]$ and
$d(T^nx,T^ny)\le\min\{L\,D(x,o(y)),2R\}$, Lemma~\ref{lem:elem}(b) gives
\[
  |\widehat T^nv-\widehat T^nw|=\chord(T^nx,T^ny)
  \le L\sup_{z\in o(y)}\chord(x,z)\le\frac{L}{\cos R}\,\widehat D(v,\widehat o(w)).
\]
(d) is clear since $\iota$ is continuous. For (e), write $w=[y',\mu]$; then
$|\widehat T_tv-w|^2=1+\mu^2-2\mu\cos d(T_tPv,y')$, and
$\cos d=\sum_{m\ge0}(-1)^m(d^2)^m/(2m)!$ converges uniformly in $t$ because $d$
is bounded, so it lies in $Y$. (f) follows from $P\iota=\mathrm{id}_C$ and
Lemma~\ref{lem:elem}(a),(c), as in the proof of Corollary~\ref{cor:holder}.
\end{proof}

Combining Proposition~\ref{prop:transfer} with known $\CAT(0)$ theorems,
namely~\cite[Thms.~3.6 and~4.5]{eh} and~\cite[Cor.~4.5]{ejs} together
with~\cite[Thm.~3.1]{dks}, gives the following results on $C\subset\overline B(p,\rho)$ in a complete
$\CAT(\kappa)$ space, $\kappa>0$, $R=\sqrt\kappa\rho<\pi/2$.

\begin{corollary}\label{cor:transfer}
Let $(T_t)_{t\in S}$ be a semigroup action on $C$ with $\Lip(T_t)\le L$ for
all $t$, where $L\ge1$.
\begin{enumerate}
\item[(i)] \emph{(Amenable subspaces; cf.~\cite[Thm.~3.6]{eh}.)} Suppose
$Y\subset\ell^\infty(S)$ is a left amenable closed subalgebra containing the
constants, invariant under left and right translations, with
$t\mapsto d(T_tx,y)^2$ in $Y$ for all $x,y\in C$. If $L<\sqrt2\cos R$, then $F$
is nonempty and a continuous retract of $C$.
\item[(ii)] \emph{(Left reversible semigroups; cf.~\cite[Thm.~4.5]{eh}.)} If $S$
is a left reversible semitopological semigroup, $t\mapsto T_tx$ is continuous,
and $L<\sqrt2\cos R$, then $F$ is nonempty and a continuous retract of $C$.
\item[(iii)] \emph{(Orbit Lipschitzian maps; cf.~\cite[Cor.~4.5]{ejs}.)} If
$T:C\to C$ is orbit uniformly $L$-Lipschitzian with $1\le L<\sqrt2\cos R$, then
$T$ has a fixed point.
\end{enumerate}
\end{corollary}

\begin{proof}
$\hC$ is a bounded complete $\CAT(0)$ space (Lemma~\ref{lem:hatC}). For (i) and
(ii), apply~\cite[Thms.~3.6 and~4.5]{eh} to $(\widehat T_t)$, whose hypotheses
hold by Proposition~\ref{prop:transfer}(b),(d),(e), and transfer the retraction
by (f). For (iii), the Lif\v{s}ic characteristic of a complete $\CAT(0)$ space is
at least $\sqrt2$~\cite[Thm.~3.1]{dks}, so~\cite[Cor.~4.5]{ejs} applies to
$\widehat T$ on $\hC$ by (c).
\end{proof}

\begin{remark}
Theorem~\ref{thm:main} gives the larger constant $\frac\pi2\cos R$, but it needs a
left invariant mean on all of $\ell^\infty(S)$. Corollary~\ref{cor:transfer}(i)
needs invariance only on a subalgebra $Y$, (ii) covers left reversible
semigroups, which need not be left amenable, and (iii) covers maps that need not
be continuous. In case (iii) the constant $\sqrt2$ cannot be replaced by
Ma's constant $\pi/2$, even in Hilbert space (Example~\ref{ex:orbit}). We do
not know whether $\pi/2$ can replace $\sqrt2$ in cases (i) and (ii). For $\kappa\le0$ the results
of~\cite{eh,ejs} apply directly, since $\CAT(\kappa)$ spaces are $\CAT(0)$.
\end{remark}

\section{Round caps: a spherical Baillon map and the exact threshold}\label{sec:caps}

In this section $K_R$ denotes the closed ball of radius $R\in(0,\pi/2)$ about
the pole $p=(1,0,0,\ldots)$ in the unit sphere $S(\ell^2)$ of real $\ell^2$, with
the intrinsic distance $d(x,y)=\arccos\langle x,y\rangle$. Thus $K_R$ consists
of the unit vectors whose first coordinate is at least $\cos R>0$.

\paragraph{The cap is a complete convex $\CAT(1)$ space.} The sphere
$S(\ell^2)$ is $\CAT(1)$: the Euclidean cone over it is $\ell^2$, via
$[y,\lambda]\mapsto\lambda y$ (as for finite-dimensional spheres,
\cite[Prop.~I.5.8]{bh}), pre-Hilbert spaces are $\CAT(0)$~\cite[p.~167]{bh},
and by Berestovskii's theorem~\cite[Thm.~II.3.14]{bh} a cone $C_0Y$ is $\CAT(0)$
if and only if $Y$ is $\CAT(1)$. Alternatively, every geodesic triangle in
$S(\ell^2)$ lies in the span of its three vertices, hence in a copy of the unit
sphere of dimension at most two, so triangles of perimeter less than $2\pi$
satisfy the $\CAT(1)$ inequality with equality. The cap is convex: the shorter
great-circle arc between two points of $K_R$ traces the normalized chord
between them, and normalization can only increase its first coordinate, which
is positive, so the arc stays in $K_R$. (In finite dimension this is the
convexity of balls of radius $<\pi/2$, \cite[Prop.~I.2.11]{bh}.) Hence $K_R$ is
$\CAT(1)$, since a $\pi$-convex subset of a $\CAT(1)$ space is $\CAT(1)$ with the
induced metric~\cite[Ex.~II.1.15(1)]{bh}. Finally $K_R$ is complete, since the
chord distance $2\sin(d/2)$ has the same Cauchy sequences as $d$. The same argument,
with the Minkowski form in place of the inner product, applies to
$\mathbb H^\infty$ in Section~\ref{sec:neg}.

Write $\ell^2=\mathbb Rp\oplus H$, where $H=p^\perp=\{x\in\ell^2:x_0=0\}$ is the
space of the remaining coordinates, and write points of $K_R$ as
\[
  x=(\cos r,\ \sin r\,u)=\cos r\,p+\sin r\,u,\qquad r=d(p,x)\in[0,R],
\]
with $u$ a unit vector in $H$ (arbitrary when $r=0$). Along a smooth path the
squared speed is $\dot r^2+\sin^2r\,\|\dot u\|^2$, because
$\langle u,\dot u\rangle=0$.

The next proposition adapts Baillon's example~\cite{baillon} to the cap: it
gives a fixed-point-free self-map of $K_R$ whose iterates are all
$\frac\pi2\frac{\sin R}{R}$-Lipschitz, a constant smaller than Baillon's $\pi/2$.

\begin{proposition}[Spherical Baillon map]\label{prop:capmap}
Let $0<R<\pi/2$ and $a=\pi/(2R)$. Let $(e_j)_{j\ge1}$ be the standard unit
vector basis of $H=p^\perp$, i.e.\ $e_1=(0,1,0,\ldots)$, $e_2=(0,0,1,0,\ldots)$,
\ldots, and let $S:H\to H$ be the right shift, $Se_j=e_{j+1}$. For
$x=\cos r\,p+\sin r\,u\in K_R$ as above, define
\[
  T(x)=\cos R\,p+\sin R\,\bigl[\cos(ar)\,e_1+\sin(ar)\,Su\bigr].
\]
Then $T$ maps $K_R$ into itself, has no fixed point and satisfies
\[
  \Lip(T^n)=\frac{\pi}{2}\,\frac{\sin R}{R}<\frac\pi2\qquad(n\ge1).
\]
\end{proposition}

\begin{proof}
At $r=0$ the last term vanishes, so $T(p)=\cos R\,p+\sin R\,e_1$ does not
depend on the choice of $u$. Every image has norm one and first coordinate $\cos R$, so it lies
on the boundary of $K_R$. There $aR=\pi/2$, and $T$ acts by
$(\cos R,\sin R\,u)\mapsto(\cos R,\sin R\,Su)$. A fixed point would lie on the
boundary and satisfy $Su=u$, which forces $u=0$, contrary to $\|u\|=1$.
Moreover $T^n=\widehat S^{\,n-1}T$ with $\widehat S=\mathrm{id}\oplus S$, which
preserves inner products, so $d(T^nx,T^ny)=d(Tx,Ty)$ for all $n\ge1$.

Let $y=(\cos s,\sin s\,v)$. Expanding squared chord distances gives
\begin{align*}
  \|x-y\|^2&=4\sin^2\!\bigl((r-s)/2\bigr)+\sin r\sin s\,\|u-v\|^2,\\
  \|Tx-Ty\|^2&=\sin^2R\Bigl[4\sin^2\!\bigl(a(r-s)/2\bigr)
     +\sin(ar)\sin(as)\,\|u-v\|^2\Bigr].
\end{align*}
Since $a\ge1$ and $aR=\pi/2$, the decrease of $\sin t/t$ on $(0,\pi/2]$ gives
$\sin(at)\le a\sin t$ for $0\le t\le R$. Applying this at $t=|r-s|/2$, $r$ and
$s$ gives $\|Tx-Ty\|\le L\|x-y\|$ with $L=a\sin R$. To pass from chords to
spherical distances, divide the arc from $x$ to $y$ into $m$ equal pieces of
length $h=d(x,y)/m$. Consecutive image points have chord distance at most
$2L\sin(h/2)$, so for large $m$
\[
  d(Tx,Ty)\le2m\arcsin\bigl(L\sin(h/2)\bigr)\longrightarrow L\,d(x,y).
\]
The bound is attained in the limit along every meridian: for
$x_r=(\cos r,\sin r\,u)$,
\[
  \frac{d(Tp,Tx_r)}{d(p,x_r)}=\frac{2\arcsin\bigl(\sin R\sin(ar/2)\bigr)}{r}\longrightarrow a\sin R
  \qquad(r\downarrow0).
\]
\end{proof}

At $R=\pi/4$ the constant equals $\sqrt2$, and for $0<R<\pi/4$ it lies strictly
between $\sqrt2$ and $\pi/2$, approaching $\pi/2$ as $R\downarrow0$. Thus even
arbitrarily small caps carry counterexamples to a fixed point theorem covering
the whole range $L<\pi/2$. Scaling distances by $1/\sqrt\kappa$ gives a
$\CAT(\kappa)$ cap of radius $\rho=R/\sqrt\kappa$ with the same Lipschitz ratios.

The next theorem shows that, on round caps, the constant of
Proposition~\ref{prop:capmap} is optimal: every uniformly Lipschitzian self-map
of a round cap with a smaller constant has a fixed point. Hence
$\frac\pi2\frac{\sin R}{R}$ is the exact fixed point threshold for round caps,
the positive curvature analogue of Ma's threshold $\pi/2$ for Hilbert balls.

\begin{theorem}[Exact threshold on round caps]\label{thm:roundcap}
Let $K$ be the full closed geodesic ball of radius $\rho$ in a round real
Hilbert sphere of curvature $\kappa>0$, with $0<R=\sqrt\kappa\,\rho<\pi/2$. Every
$T:K\to K$ with
\[
   \sup_{n\ge1}\Lip(T^n)<L_*(R)=\frac{\pi}{2}\,\frac{\sin R}{R}
\]
has a fixed point. The constant is sharp already on the sphere of $\ell^2$, by
Proposition~\ref{prop:capmap}.
\end{theorem}

\begin{proof}
Scaling by $\sqrt\kappa$ we may assume $K=K_R$ on the unit sphere. Let
$H=p^\perp$ and define $\Phi:K_R\to H$ by $\Phi(\cos r\,p+\sin r\,u)=ru$, with
$\Phi(p)=0$. This is the logarithm map at $p$, that is, the inverse of the
exponential map $\exp_p(ru)=\cos r\,p+\sin r\,u$ of the sphere~\cite[I.6.16]{bh},
and it is a bijection of $K_R$ onto the closed ball $\overline B_H(0,R)$.

We compare speeds. Let $\gamma(t)=\cos r(t)\,p+\sin r(t)\,u(t)$ be a smooth
path in $K_R$ with $r(t)>0$, where $u(t)$ is a unit vector of $H$, and let
$c=\Phi\circ\gamma=r\,u$. Since $\|u\|=1$ we have $\langle u,\dot u\rangle=0$,
and $\dot u\in H$; hence $p$, $u$ and $\dot u$ are mutually orthogonal. From
\[
  \dot\gamma=-\sin r\,\dot r\,p+\cos r\,\dot r\,u+\sin r\,\dot u,\qquad
  \dot c=\dot r\,u+r\,\dot u
\]
we get
\[
  \|\dot\gamma\|^2=\dot r^2+\sin^2r\,\|\dot u\|^2,\qquad
  \|\dot c\|^2=\dot r^2+r^2\|\dot u\|^2 ;
\]
the first is the spherical metric in polar coordinates, pulled back by
$\exp_p$~\cite[Prop.~I.6.17(2)]{bh}. Since $\sin r\le r$, and since $r/\sin r$
is increasing on $(0,\pi/2)$, so that $r\le (R/\sin R)\sin r$ for $r\le R$,
\begin{equation}\label{eq:speeds}
  \|\dot\gamma\|\le\|\dot c\|\le\frac{R}{\sin R}\,\|\dot\gamma\| .
\end{equation}
If $r$ vanishes somewhere, the coordinate $u$ is not defined there. The paths
used below are then a great-circle arc or a segment through the centre, which
splits into two radial pieces; on each piece $u$ is constant, $\dot u=0$, both
speeds equal $|\dot r|$, and \eqref{eq:speeds} holds trivially.

Let $x,y\in K_R$ and let $\gamma:[0,1]\to K_R$ be the great-circle arc from
$x$ to $y$, parametrized proportionally to arc length; it lies in $K_R$, which
is convex, and $\int_0^1\|\dot\gamma\|\,dt=d(x,y)$. Then $c=\Phi\circ\gamma$
joins $\Phi x$ to $\Phi y$, and by \eqref{eq:speeds}
\[
  \|\Phi x-\Phi y\|\le\int_0^1\|\dot c\|\,dt\le\frac{R}{\sin R}\int_0^1\|\dot\gamma\|\,dt
  =\frac{R}{\sin R}\,d(x,y).
\]
Let $a,b\in\overline B_H(0,R)$ and let $c(t)=(1-t)a+tb$, $t\in[0,1]$, be the
segment from $a$ to $b$; it lies in the ball, which is convex, and
$\int_0^1\|\dot c\|\,dt=\|a-b\|$. Then $\gamma=\Phi^{-1}\circ c$ is a path in
$K_R$ from $\Phi^{-1}a$ to $\Phi^{-1}b$, and since the spherical distance is
the infimum of lengths of paths on the sphere, \eqref{eq:speeds} gives
\[
  d(\Phi^{-1}a,\Phi^{-1}b)\le\int_0^1\|\dot\gamma\|\,dt\le\int_0^1\|\dot c\|\,dt=\|a-b\| .
\]
Hence
\[
  \Lip(\Phi)\le\frac{R}{\sin R},\qquad\Lip(\Phi^{-1})\le1 .
\]
Put $A=\Phi T\Phi^{-1}$. Since $A^n=\Phi T^n\Phi^{-1}$, the distortion enters
only once for each iterate:
$\Lip(A^n)\le\Lip(\Phi)\Lip(T^n)\Lip(\Phi^{-1})\le\frac{R}{\sin R}\Lip(T^n)$, so
$\sup_n\Lip(A^n)<\frac\pi2$. The Hilbert space
theorem~\cite{ma,tingley} gives $v$ with $Av=v$, and then
$T\Phi^{-1}(v)=\Phi^{-1}(v)$.
\end{proof}

\begin{remark}
The same conjugation applies to a semigroup action with a left invariant
mean, since the closed Hilbert ball is a bounded complete $\CAT(0)$ space.
Ma's Theorem~4~\cite{ma} then gives a common fixed point for uniform bounds
$L<L_*(R)$, together with an orbit error bound with the extra factor
$R/\sin R$.
The threshold $L_*(R)$ decreases strictly from $\pi/2$ to $1$ as $R$ increases
from $0$ to $\pi/2$. Each $L$ strictly between $\sqrt2$ and $\pi/2$ is the exact
threshold for a unique $R\in(0,\pi/4)$. For fixed physical radius $\rho$,
increasing the curvature lowers the threshold.
\end{remark}

\section{Negative curvature and \texorpdfstring{$\mathbb R$}{R}-trees}\label{sec:neg}

In this section no bound on the size of the sets is imposed: for $\kappa\le0$
geodesics are unique, balls are convex and barycenters exist at every scale,
so the restriction $\sqrt\kappa\rho<\pi/2$ of the positive case has no
counterpart.

\subsection{Case \texorpdfstring{$\kappa<0$}{κ < 0}}
A $\CAT(\kappa)$ space with $\kappa<0$ is $\CAT(0)$~\cite[Thm.~II.1.12]{bh},
so Ma's Theorem~4~\cite{ma} applies verbatim: for every nonempty bounded
closed convex $C$ in a complete $\CAT(\kappa)$ space, $\kappa<0$, of any
diameter, every action as in Theorem~\ref{thm:main} with uniform bound
$1\le L<\pi/2$ has a common fixed point, with
$\dist(x,F)\le(M_sd(T_sx,x)^2)^{1/2}/\sqrt{1-(2L/\pi)^2}$, and the H\"older
retraction of~\cite[Thm.~6]{ma}. The question is whether negative curvature
raises the threshold $\pi/2$, just as positive curvature lowers it
(Theorem~\ref{thm:bounds}). For $\kappa<0$ let $\Lambda^-_\kappa$ be the supremum of
those $L$ such that every $T:C\to C$ with $\sup_n\Lip(T^n)<L$ has a fixed
point, for every nonempty bounded closed convex $C$ in every complete
$\CAT(\kappa)$ space. Let $\Lambda_{\mathbb H}(R)$ be the same threshold for the
single set $\overline B(p,R)$ in the infinite-dimensional real hyperbolic
space $\mathbb H^\infty$ of curvature $-1$.

We use the hyperboloid model: $\mathbb H^\infty=\{x=(x_0,\bar x)\in\mathbb
R\oplus\ell^2:\ x_0^2-\|\bar x\|^2=1,\ x_0>0\}$ with
$\cosh d(x,y)=x_0y_0-\langle\bar x,\bar y\rangle$. It is a complete
$\CAT(-1)$ space: any three points lie in the intersection of $\mathbb H^\infty$
with a linear subspace of dimension at most three, which is a totally geodesic
copy of $\mathbb H^k$, $k\le2$ (the same argument as for the sphere in Section~\ref{sec:caps}).
Let $p=(1,0)$ and write points of $\overline B(p,R)$ as
\[
 x=(\cosh r,\ \sinh r\,u),\qquad 0\le r\le R,\quad u\in\ell^2,\ \|u\|=1 .
\]
Along a smooth path the squared speed is $\dot r^2+\sinh^2r\,\|\dot u\|^2$,
because $\langle u,\dot u\rangle=0$.

The next two results show that negative curvature does not raise the
threshold. Proposition~\ref{prop:hyp} is the hyperbolic analogue of Baillon's
example: a fixed-point-free self-map of the ball of radius $R$ in
$\mathbb H^\infty$ whose iterates are all $(\pi/2)(\sinh R/R)$-Lipschitz, a
constant that tends to $\pi/2$ as $R\to0$. Lemma~\ref{lem:local} shows that
such a map on a small convex piece of a set gives a fixed-point-free map on the
whole set with no larger constants. Together with Ma's theorem they give the
exact threshold $\pi/2$ in Theorem~\ref{thm:neg}.

\begin{proposition}[Hyperbolic Baillon map]\label{prop:hyp}
Let $R>0$, $a=\pi/(2R)$, $(e_j)$ the unit vector basis of $\ell^2$ and $S$ the
right shift. The map $T:\overline B(p,R)\to\overline B(p,R)$,
\[
  T(x)=\bigl(\cosh R,\ \sinh R\,[\cos(ar)\,e_1+\sin(ar)\,Su]\bigr),
\]
has no fixed point and satisfies
$\Lip(T^n)=\frac{\pi}{2}\frac{\sinh R}{R}$ for every $n\ge1$.
\end{proposition}

\begin{proof}
At $r=0$ the second term vanishes, so $T$ is well defined. Each image has
$x_0=\cosh R$, so it lies on the sphere $\partial B(p,R)$; there $aR=\pi/2$ and
$T(\cosh R,\sinh R\,u)=(\cosh R,\sinh R\,Su)$. A fixed point would give
$Su=u$ with $\|u\|=1$, which is impossible. The linear map
$\widehat S=\mathrm{id}\oplus S$ preserves the Minkowski form and fixes $p$, so
it is an isometry of $\mathbb H^\infty$, and $T^n=\widehat S^{\,n-1}T$; hence
$\Lip(T^n)=\Lip(T)$.

The image of a path with polar coordinates $(r,u)$ is
$(\cosh R,\sinh R\,w)$ with $w=\cos(ar)e_1+\sin(ar)Su$, a unit vector, so its
squared speed is
$\sinh^2R\,\|\dot w\|^2=\sinh^2R\bigl(a^2\dot r^2+\sin^2(ar)\|\dot u\|^2\bigr)$.
Since $\sin(ar)\le ar\le a\sinh r$, this is at most
$a^2\sinh^2R\,(\dot r^2+\sinh^2r\|\dot u\|^2)$. Integrating along the geodesic
between two points of the (convex) ball, split at $p$ if it passes through $p$,
gives $\Lip(T)\le a\sinh R$. Along a meridian $x_r=(\cosh r,\sinh r\,u)$,
$\cosh d(Tp,Tx_r)=\cosh^2R-\sinh^2R\cos(ar)$, so
$d(Tp,Tx_r)/r\to a\sinh R$ as $r\downarrow0$.
\end{proof}

\begin{lemma}[Localization]\label{lem:local}
Let $C$ be a bounded closed convex subset of a complete $\CAT(0)$ space and
$B\subset C$ closed and convex. If $T_B:B\to B$ has no fixed point, then
$T=T_B\circ\pi_B:C\to C$ has no fixed point and
$\Lip(T^n)\le\Lip(T_B^n)$ for all $n\ge1$.
\end{lemma}

\begin{proof}
The metric projection $\pi_B$ is $1$-Lipschitz and fixes $B$
pointwise~\cite[Prop.~II.2.4]{bh}. Since $T$ takes values in $B$,
$T^n=T_B^n\circ\pi_B$, so $\Lip(T^n)\le\Lip(T_B^n)$. A fixed point of $T$ would
lie in $T(C)\subset B$ and be a fixed point of $T_B$.
\end{proof}

\begin{theorem}\label{thm:neg}
Let $\kappa<0$.
\begin{enumerate}
\item[(a)] $\Lambda^-_\kappa=\pi/2$.
\item[(b)] More precisely, let $C$ be a bounded closed convex subset of a
complete $\CAT(\kappa)$ space that contains, for arbitrarily small
$\varepsilon>0$, a closed convex subset isometric to a ball of radius
$\varepsilon$ in $\mathbb H^\infty_\kappa$ (the space $\mathbb H^\infty$
rescaled to curvature $\kappa$). Then the fixed point threshold of $C$ itself
is exactly $\pi/2$. In particular $\Lambda_{\mathbb H}(R)=\pi/2$ for every
$R>0$, however large.
\end{enumerate}
\end{theorem}

\begin{proof}
Ma's theorem gives the lower bounds. In $\mathbb H^\infty_\kappa$ the ball
$\overline B(p,\varepsilon)$ carries the map of Proposition~\ref{prop:hyp}
with constant
$\frac\pi2\sinh(\sqrt{-\kappa}\,\varepsilon)/(\sqrt{-\kappa}\,\varepsilon)$, which
tends to $\pi/2$ as $\varepsilon\downarrow0$. This gives (a), and
Lemma~\ref{lem:local} transfers these maps to $C$, which gives (b). Every ball
$\overline B(q,R)$ of $\mathbb H^\infty$ contains the convex balls
$\overline B(q,\varepsilon)$, $\varepsilon\le R$.
\end{proof}

Since rescaling changes $\kappa$, the curvature only has a definite meaning
once the size of the set is fixed. The next corollary fixes it: for sets of
diameter $1$ in a $\CAT(\kappa)$ space, $\kappa<0$, the threshold is still
exactly $\pi/2$, whatever $\kappa$ is, and this remains true for maps defined
only on such a set. In particular, no constant depending on $\kappa$ and larger
than $\pi/2$, such as the constant of~\cite[Thm.~6.4]{efl} when $\kappa<-1.797$, can be a fixed point
threshold for these sets (see Remark~\ref{rem:lif}).

\begin{corollary}[Sets of diameter $1$]\label{cor:diam1}
Let $\kappa<0$.
\begin{enumerate}
\item[(a)] If $C$ is a complete $\CAT(\kappa)$ space with
$\operatorname{diam}C=1$ (for instance a closed convex subset of diameter $1$ of
a complete $\CAT(\kappa)$ space), every $T:C\to C$ with
$\sup_n\Lip(T^n)<\pi/2$ has a fixed point. If moreover
$L:=\sup_n\Lip(T^n)\ge1$ and $M$ is a Banach limit, then
$\dist(x,\operatorname{Fix}T)\le(M_nd(T^nx,x)^2)^{1/2}/\sqrt{1-(2L/\pi)^2}$ for
every $x\in C$.
\item[(b)] The constant $\pi/2$ is optimal for each fixed $\kappa<0$, even for
maps defined only on a space of diameter $1$: the ball
$C=\overline B(p,\tfrac12)$ of $\mathbb H^\infty_\kappa$ is itself a complete
$\CAT(\kappa)$ space of diameter $1$, and
for every $L>\pi/2$ it carries a fixed-point-free map with
$\sup_n\Lip(T^n)<L$.
\end{enumerate}
\end{corollary}

\begin{proof}
(a) is Ma's theorem, with Banach's theorem when $\sup_n\Lip(T^n)<1$. For (b), points $(\cosh r,\sinh r\,u)$ and
$(\cosh r,-\sinh r\,u)$ of the ball (in curvature $-1$ coordinates) show that
$\operatorname{diam}\overline B(p,\rho)=2\rho$, so $C$ has diameter $1$.
Since $C$ contains the balls $\overline B(p,\varepsilon)$, $\varepsilon\le\frac12$,
Theorem~\ref{thm:neg}(b) applies. The maps so obtained,
$T_B\circ\pi_B$ with $B=\overline B(p,\varepsilon)$, are defined on $C$ alone
and use nothing outside $C$.
\end{proof}

Normalizing the diameter fixes the largest scale but not the smallest one, and
Lemma~\ref{lem:local} shows that the threshold is decided at the smallest
scales. This is why the diameter-one normalization, under which
$\sqrt{-\kappa}$ measures the curvature relative to the size of $C$, still
gives no dependence on $\kappa$.

\begin{remark}[No threshold depending only on $\kappa$]\label{rem:nokappa}
Theorem~\ref{thm:neg} rules out any improvement of the form
$L<\Theta(\kappa)$ with $\Theta(\kappa)>\pi/2$, valid on all bounded closed
convex subsets of complete $\CAT(\kappa)$ spaces, and in particular a bound
$\Theta(\kappa)\to2$ as $\kappa\to-\infty$. The obstruction is local:
the fixed point problem always contains its own small-scale version (by
Lemma~\ref{lem:local}), and at small scales a $\CAT(\kappa)$ space may be as
flat as a Hilbert ball. Curvature $\le\kappa$ is an upper bound, and does not
prevent such almost flat convex pieces. A bound that improves with $\kappa$
requires an additional \emph{lower} control of the geometry at every scale
that excludes these pieces, as in $\mathbb R$-trees (Theorem~\ref{thm:tree}).
\end{remark}

\begin{remark}[Lif\v{s}ic characteristic of $\CAT(\kappa)$, $\kappa<0$]\label{rem:lif}
In~\cite[\S6.1]{efl} the Lif\v{s}ic characteristic is approached through the
model plane $M^2_\kappa$. The computation in~\cite[Prop.~6.1]{efl} places $x,y$
at distance $r=1$ and finds the extremal configuration at that scale, with
value $c(\sqrt{-\kappa})$, where
\[
   c(s)=\frac{\operatorname{arccosh}(\cosh^2 s)}{s}.
\]
The same configuration at distance $r$ gives $c(\sqrt{-\kappa}\,r)$. Since $c$
increases from $\sqrt2$ (as $s\downarrow0$) to $2$ (as $s\to\infty$), the
regularity of balls in $M^2_\kappa$ improves with the scale, but the definition
of $\varkappa(X)$ requires it for all $r>0$, and small balls of $M^2_\kappa$ are
almost Euclidean. Hence the scale-uniform value is $\varkappa(M^2_\kappa)=\sqrt2$,
and~\cite[Prop.~6.2]{efl} yields $\varkappa(X)\ge\sqrt2$, as in~\cite{dks}.
This is forced by Theorem~\ref{thm:neg}: $c(s)>\pi/2$ for
$s>s_*\approx1.3406$, so for $\kappa<-s_*^2\approx-1.797$ the bound
$L<c(\sqrt{-\kappa})$ of~\cite[Thm.~6.4]{efl} would exceed $\pi/2$, while small
balls of the rescaled $\mathbb H^\infty$ carry fixed-point-free maps with
uniform constant arbitrarily close to $\pi/2$. For instance, for $\kappa=-4$,
$c(2)\approx1.671$, and the ball of radius $0.05$ carries the map of
Proposition~\ref{prop:hyp} with constant $\frac\pi2\sinh(0.1)/0.1\approx1.573$.
What the scale-dependent value $c(\sqrt{-\kappa}\,r)$ does show is that
negative curvature helps only at scales $r\gtrsim1/\sqrt{-\kappa}$; Ma's
theorem already gives $\pi/2>\sqrt2$ at all scales, and
Theorem~\ref{thm:neg} shows that $\pi/2$ cannot be improved uniformly.
\end{remark}

\begin{theorem}[Lif\v{s}ic characteristic of $\CAT(0)$ spaces]\label{thm:lifchar}
Let $X$ be a complete $\CAT(0)$ space with at least two points. Then
$\varkappa(X)=2$ if $X$ is an $\mathbb R$-tree and $\varkappa(X)=\sqrt2$ otherwise. In
particular, for every $\kappa<0$, every complete $\CAT(\kappa)$ space that is not
an $\mathbb R$-tree, including the model spaces $M^n_\kappa$, $2\le n\le\infty$,
has $\varkappa(X)=\sqrt2$. Hence the Lif\v{s}ic characteristic of $\CAT(\kappa)$
spaces does not depend on $\kappa<0$, contrary to the conjecture
in~\cite[Remark~1]{dks}, and the value of~\cite[Prop.~6.1]{efl} is the
regularity at the single scale $r=1$.
\end{theorem}

\begin{proof}
The lower bound $\varkappa(X)\ge\sqrt2$ and the value $2$ for $\mathbb R$-trees are
in~\cite[Thm.~3.1]{dks}. Suppose $X$ is not an $\mathbb R$-tree. Since $X$ is
uniquely geodesic, some geodesic triangle is not a tripod: otherwise
$[y,x]\cap[x,z]=\{x\}$ would force $x$ to be the centre of the tripod on
$x,y,z$, i.e.\ $[y,z]=[y,x]\cup[x,z]$. Let $v$ be a vertex of such a triangle and
$\gamma:[0,b]\to X$ the opposite side, with unit speed. The function
$f(t)=d(v,\gamma(t))$ is convex and $1$-Lipschitz. If $|f'|=1$ almost
everywhere, then $f'$, being nondecreasing, equals $-1$ and then $+1$, so
$f(t)=f(t_0)+|t-t_0|$ for some $t_0\in[0,b]$. Then $\gamma(t_0)$ lies on the
geodesics from $v$ to $\gamma(0)$ and to $\gamma(b)$, and the triangle is a tripod
with centre $\gamma(t_0)$, a contradiction. Hence there is an interior point
$t_1$ where $f$ is differentiable with $|f'(t_1)|<1$. Put $p=\gamma(t_1)$ and
$c(s)=\gamma(t_1+s)$, a unit speed geodesic issuing from $p$. The first
variation formula~\cite[Cor.~II.3.6]{bh} states that for a geodesic $c$
issuing from $p=c(0)$ and a point $y\ne p$,
\[
  \lim_{s\downarrow0}\frac{d(c(0),y)-d(c(s),y)}{s}=\cos\angle_p(c,y),
\]
where $\angle_p(c,y)$ is the Alexandrov angle at $p$ between $c$ and the
geodesic $[p,y]$. With $y=v$ the left-hand side is $-f'(t_1)$, so the angle
$\theta=\angle_p(c,v)$ satisfies $\cos\theta=-f'(t_1)$, and $0<\theta<\pi$.

The completed space of directions $\Sigma_p$ is $\CAT(1)$~\cite[Thm.~II.3.19]{bh},
and the two directions are joined in it by a geodesic of length $\theta<\pi$.
The Euclidean cone over this geodesic is a flat sector of angle $\theta$, so
it contains a Euclidean disc. Place in this disc the
configuration $x=(0,0)$, $y=(0,1)$, $u=(-1,0)$, $w=(1,0)$, for which
\[
  d(x,y)=d(x,u)=d(x,w)=1,\qquad d(y,u)=d(y,w)=\sqrt2,\qquad d(u,w)=2 .
\]
Each of the four points is a pair (direction $\xi_i\in\Sigma_p$, radius
$\rho_i$). Approximate each $\xi_i$ by the direction of a geodesic $c_i$ issuing
from $p$, and put $x_i^\varepsilon=c_i(\varepsilon\rho_i)$. Since in a $\CAT(0)$
space Alexandrov angles are limits of comparison
angles~\cite[Prop.~II.3.1]{bh}, the Euclidean law of cosines gives
$d(x^\varepsilon_i,x^\varepsilon_j)/\varepsilon\to$ the cone distance, up to an
error controlled by the approximation of the directions. Hence, for every
$\eta>0$, there are points $x',y',u',w'\in X$ and $r>0$ with all six mutual
distances within a factor $1\pm\eta$ of $r$ times those above.

Let $k>\sqrt2$ and $\mu,\alpha\in(0,1)$. Choose $\eta$ with
$1-\eta\ge1-\mu$, $\sqrt2(1+\eta)\le k$, $1+\eta\le1+\mu$ and $2(1-\eta)>2\alpha$.
Then $d(x',y')\ge(1-\mu)r$, and $u',w'\in B(x',(1+\mu)r)\cap
B(y',k(1+\mu)r)$, while $d(u',w')>2\alpha r$, so no ball $B(z,\alpha r)$ contains
this intersection. Balls of $X$ are therefore not $k$-regular for any
$k>\sqrt2$, and $\varkappa(X)=\sqrt2$.
\end{proof}

\begin{remark}
In positive curvature the corresponding question concerns classes, not single
spaces: a nondegenerate interval of arbitrarily small diameter is $\CAT(1)$ and
has characteristic $2$, while the value
$\operatorname{arccos}(\cos^2\sqrt\kappa)/\sqrt\kappa$ proposed
in~\cite[Remark~6.5]{efl} is smaller than $2$. At best that value can be a lower
bound for a class of bounded $\CAT(\kappa)$ spaces.
\end{remark}

\begin{remark}
Flattening $\overline B(p,R)\subset\mathbb H^\infty$ by $\log_p$ as
in Theorem~\ref{thm:roundcap} gives $\Lip(\log_p)\le1$ and $\Lip(\exp_p)\le\sinh R/R$,
which only yields $\frac\pi2\frac{R}{\sinh R}<\frac\pi2$: the distortion enters
on the wrong side; by Theorem~\ref{thm:neg}(b) no flattening argument can give
more than $\pi/2$ on hyperbolic balls. We do not know whether a
fixed-point-free map with $\sup_n\Lip(T^n)=\pi/2$ exists on a bounded
convex subset of a $\CAT(\kappa)$ space with $\kappa<0$.
\end{remark}

\subsection{Localization of orbits at the curvature scale}\label{sec:local}
Remark~\ref{rem:lif} shows that the computation of~\cite{efl} does
not give a fixed point threshold. It does give a correct statement at
scales above the curvature scale, which we now prove. It is a hyperbolic form
of Lif\v{s}ic's inequality. Put
\[
  h(s)=\operatorname{arccosh}(\cosh^2s),\qquad c(s)=\frac{h(s)}{s}\quad(s>0),
\]
so that $c(\sqrt{-\kappa})$ is the constant of~\cite[Prop.~6.1]{efl}.

\begin{lemma}\label{lem:c}
$c$ is strictly increasing on $(0,\infty)$, with $c(0^+)=\sqrt2$ and
$c(\infty)=2$. For $L\ge1$ the function
$g_L(r)=\operatorname{arccosh}\bigl(\cosh(Lr)/\cosh r\bigr)$ is nondecreasing on
$[0,\infty)$, and $g_L(r)<r$ if and only if $L<c(r)$. For $L>1$ the ratio
$g_L(s)/s$ is strictly decreasing on $(0,\infty)$, from $\sqrt{L^2-1}$ to $L-1$.
\end{lemma}

\begin{proof}
Differentiating $\cosh h=\cosh^2s$ and using
$\sinh h=\sqrt{\cosh^4s-1}=\sinh s\sqrt{\cosh^2s+1}$ gives
$h'(s)=2/\sqrt{1+\operatorname{sech}^2s}$, which increases from $\sqrt2$ to $2$.
Hence $h$ is strictly convex with $h(0)=0$, so $h(s)/s$ is strictly
increasing, with the stated limits. For $g_L$, the derivative of
$\cosh(Lr)/\cosh r$ has the sign of $L\tanh(Lr)-\tanh r\ge0$. Next,
$g_L(r)<r$ iff $\cosh(Lr)<\cosh^2r$ iff $Lr<h(r)$.

For the monotonicity of $g_L(s)/s$, fix $a>1$ and let
$F_a(x)=\cosh(a\operatorname{arccosh}x)$ on $[1,\infty)$. At $x=\cosh u$,
$F_a'(x)=a\sinh(au)/\sinh u$, and $u\mapsto\sinh(au)/\sinh u$ is strictly
increasing on $(0,\infty)$ because its logarithmic derivative
$a\coth(au)-\coth u$ has the sign of $a\tanh u-\tanh(au)>0$, by strict
concavity of $\tanh$ on $[0,\infty)$. So $F_a$ is strictly convex. Let $s>0$ and
$t=g_L(s)>0$. Then $\cosh(Ls)=\cosh s\cosh t=\frac12(\cosh(s+t)+\cosh(s-t))$,
and $s+t\ne|s-t|$, so strict Jensen gives
\[
  \cosh(aLs)=F_a\Bigl(\tfrac{\cosh(s+t)+\cosh(s-t)}2\Bigr)
  <\tfrac{\cosh(a(s+t))+\cosh(a(s-t))}2=\cosh(as)\cosh(at).
\]
Hence $g_L(as)<at=a\,g_L(s)$. The limits follow from
$\cosh(Lr)/\cosh r=1+\frac12(L^2-1)r^2+O(r^4)$ as $r\to0$ and
$g_L(r)=(L-1)r+O(1)$ as $r\to\infty$.
\end{proof}

The proof of the hyperbolic Lif\v{s}ic inequality below needs an exact
formula, in the hyperbolic plane, for the distance from a point to the points of
a geodesic segment in terms of its distances to the endpoints; by $\CAT(-1)$
comparison it then gives an upper bound in $X$. In the Euclidean plane this is
Stewart's theorem on the length of a cevian: if $z_t$ lies on a segment $[y,x]$
of length $a$ with $|y-z_t|=t$, then
\[
  |u-z_t|^2=\frac{a-t}{a}\,|u-y|^2+\frac{t}{a}\,|u-x|^2-t(a-t).
\]
The next lemma is its hyperbolic counterpart, in which squared distances are
replaced by hyperbolic cosines and the linear weights by hyperbolic sines; for
small triangles it reduces to Stewart's theorem.

\begin{lemma}[Hyperbolic Stewart identity]\label{lem:stewart}
Let $\bar y,\bar x,\bar u\in\mathbb H^2$ with $a=d(\bar y,\bar x)>0$, and let
$\bar z_t\in[\bar y,\bar x]$ with $d(\bar y,\bar z_t)=t$. Then
\[
  \cosh d(\bar u,\bar z_t)=\frac{\cosh d(\bar u,\bar y)\,\sinh(a-t)
     +\cosh d(\bar u,\bar x)\,\sinh t}{\sinh a}.
\]
\end{lemma}

\begin{proof}
Let $p=d(\bar u,\bar y)$ and $\theta$ the angle at $\bar y$. By the hyperbolic
law of cosines, $\cosh d(\bar u,\bar z_t)=\cosh t\cosh p-\sinh t\sinh p\cos\theta$
and $\sinh p\cos\theta=(\cosh a\cosh p-\cosh d(\bar u,\bar x))/\sinh a$.
Substitute and use $\sinh a\cosh t-\cosh a\sinh t=\sinh(a-t)$.
\end{proof}

Recall the asymptotic centers of Section~\ref{sec:bary}. For $T:C\to C$ and
$x\in C$ let $A(x)$ be the asymptotic center of $(T^nx)_n$ in $C$ and
$r(x)=\limsup_nd(A(x),T^nx)$ its asymptotic radius.

\begin{proposition}[Hyperbolic Lif\v{s}ic inequality]\label{prop:hlif}
Let $X$ be a complete $\CAT(-1)$ space, $C\subset X$ bounded, closed and
convex, and $T:C\to C$ with $\Lip(T^n)\le L$ for all $n\ge1$, where $L\ge1$.
For every $x\in C$, with $y=A(x)$ and $r=r(x)$,
\[
  \cosh d(y,T^jy)\le\frac{\cosh(Lr)}{\cosh r}\qquad(j\ge1),
  \quad\text{that is,}\quad d(y,T^jy)\le g_L(r).
\]
\end{proposition}

\begin{proof}
If $r=0$ then $T^nx\to y$, so $T^jy=\lim_nT^{n+j}x=y$. Let $r>0$, fix $j$, and
suppose $a=d(y,T^jy)>0$. Given $\varepsilon>0$ there is $N$ with
$d(y,T^nx)\le r+\varepsilon$ for $n\ge N$; then for $n\ge N+j$,
$d(T^jy,T^nx)\le L\,d(y,T^{n-j}x)\le L(r+\varepsilon)$. For $0\le t\le a$ let
$z_t\in[y,T^jy]\subset C$ with $d(y,z_t)=t$. Take $u=T^nx$, $n\ge N+j$, and a
comparison triangle for $(y,T^jy,u)$ in $\mathbb H^2$. The $\CAT(-1)$
inequality and Lemma~\ref{lem:stewart} give
\[
  \cosh d(z_t,T^nx)\le F_\varepsilon(t):=
  \frac{\cosh(r+\varepsilon)\sinh(a-t)+\cosh(L(r+\varepsilon))\sinh t}{\sinh a}.
\]
Hence $\limsup_n d(z_t,T^nx)\le\operatorname{arccosh}F_\varepsilon(t)$. By
minimality of the asymptotic radius, $\cosh r\le F_\varepsilon(t)$ for every
$\varepsilon>0$, and so $\cosh r\le F_0(t)$ for $0\le t\le a$. Since
$F_0(0)=\cosh r$, we get $F_0'(0)\ge0$, i.e.\
$\cosh(Lr)\ge\cosh r\cosh a$.
\end{proof}

In the Euclidean limit (distances $\to0$) the inequality becomes
$d(y,T^jy)^2\le(L^2-1)r^2$, which is Lif\v{s}ic's inequality in Hilbert space
and the source of his constant $\sqrt2$.

\begin{theorem}[Localization at the curvature scale]\label{thm:localize}
Let $\kappa<0$, $X$ a complete $\CAT(\kappa)$ space, $C\subset X$ nonempty,
bounded, closed and convex, and $T:C\to C$ with $\Lip(T^n)\le L$ for all
$n\ge1$, where $1\le L<2$. Let $r_0>0$ satisfy
\[
   L<c\bigl(\sqrt{-\kappa}\,r_0\bigr)
   =\frac{\operatorname{arccosh}\bigl(\cosh^2(\sqrt{-\kappa}\,r_0)\bigr)}{\sqrt{-\kappa}\,r_0}.
\]
Then there is $y\in C$ with
\[
  \sup_{j\ge1}d(y,T^jy)\le\frac{1}{\sqrt{-\kappa}}\,
  \operatorname{arccosh}\frac{\cosh(L\sqrt{-\kappa}\,r_0)}{\cosh(\sqrt{-\kappa}\,r_0)}<r_0 .
\]
Such a $y$ is reached from any $x_0\in C$ by finitely many asymptotic
centers, $x_{k+1}=A(x_k)$; the number of steps is at most
$2+\log^+\!\bigl(r(x_0)/r_0\bigr)/\log(1/\lambda)$, where
$\lambda=\sup_{s\ge\sqrt{-\kappa}r_0}g_L(s)/s<1$.
\end{theorem}

\begin{proof}
Multiplying distances by $\sqrt{-\kappa}$ we may take $\kappa=-1$. By
Lemma~\ref{lem:c}, $L<c(r_0)\le c(s)$ for $s\ge r_0$, so $g_L(s)<s$ for
$s\ge r_0$; moreover $g_L(s)/s\to L-1<1$ as $s\to\infty$, since
$g_L(s)=(L-1)s+O(1)$. By continuity $\lambda<1$. Put $r_k=r(x_k)$. By
Proposition~\ref{prop:hlif}, $d(x_{k+1},T^jx_{k+1})\le g_L(r_k)$ for all
$j\ge1$, hence
\[
  r_{k+1}\le\limsup_jd(x_{k+1},T^jx_{k+1})\le g_L(r_k).
\]
While $r_k\ge r_0$ this gives $r_{k+1}\le\lambda r_k$, so there is a first $K$ with
$r_K<r_0$, and $K$ obeys the stated bound. Then $y=x_{K+1}$ satisfies
$d(y,T^jy)\le g_L(r_K)\le g_L(r_0)<r_0$, using that $g_L$ is nondecreasing.
\end{proof}

\begin{corollary}[Approximate fixed points]\label{cor:approx}
Under the hypotheses of Theorem~\ref{thm:localize}, without $r_0$, let
$s_L=0$ if $L\le\sqrt2$, and let $s_L>0$ be the solution of $c(s_L)=L$ if
$\sqrt2<L<2$. Then
\[
  \inf_{y\in C}\ \sup_{j\ge1}\,d(y,T^jy)\;\le\;\frac{s_L}{\sqrt{-\kappa}} .
\]
\end{corollary}

\begin{proof}
For every $r_0>s_L/\sqrt{-\kappa}$, Lemma~\ref{lem:c} gives
$L<c(\sqrt{-\kappa}r_0)$, and Theorem~\ref{thm:localize} gives a point with
displacement $<r_0$.
\end{proof}

\begin{proposition}[Orbit Lipschitzian maps]\label{prop:orbitloc}
Let $\kappa<0$, $X$ a complete $\CAT(\kappa)$ space, not necessarily bounded,
and $T:X\to X$ orbit uniformly $L$-Lipschitzian, $L\ge1$, with some bounded
orbit $o(x_0)$. Then Proposition~\ref{prop:hlif}
holds for $x$ with bounded orbit, and Theorem~\ref{thm:localize} and
Corollary~\ref{cor:approx} hold with $C=X$ and starting point $x_0$. If moreover $L<\sqrt2$, then $T$ has a fixed
point, which is the limit of $x_{k+1}=A(x_k)$.
\end{proposition}

\begin{proof}
Bounded sequences in complete $\CAT(0)$ spaces have unique asymptotic
centers~\cite{dks}, so $A(x)$ is defined whenever $o(x)$ is bounded. In the
proof of Proposition~\ref{prop:hlif} replace
$d(T^jy,T^nx)\le L\,d(y,T^{n-j}x)$ by
$d(T^jy,T^j(T^{n-j}x))\le L\,D(y,o(T^{n-j}x))=L\sup_{m\ge n-j}d(y,T^mx)$,
which is at most $L(r+\varepsilon)$ for $n\ge N+j$. If $r=0$, the same bound
gives $d(T^jy,T^{n+j}x)\le L\,D(y,o(T^nx))\to0$, so $T^jy=y$ without any
continuity. The conclusion $d(y,T^jy)\le g_L(r)$ shows that $o(y)$ is bounded,
so the iteration of Theorem~\ref{thm:localize} can be continued.

If $L<\sqrt2$, then $L<c(s)$ for all $s>0$ by Lemma~\ref{lem:c}, and
$\lambda=\sup_{s>0}g_L(s)/s<1$, because $g_L(s)/s$ is continuous, below $1$,
and tends to $\sqrt{L^2-1}<1$ as $s\to0$ and to $L-1<1$ as $s\to\infty$. As in
the proof of Proposition~\ref{prop:tworegime}, $r_k\le\lambda^kr(x_0)$ and
$d(x_{k+1},x_k)\le r_k+\delta_k\le2\lambda^{k-1}r(x_0)$ for $k\ge1$, so $x_k\to p$.
For each $j$,
\[
  d(T^jp,p)\le L\,D(p,o(x_k))+d(T^jx_k,x_k)+d(x_k,p)
  \le(L+1)\,d(p,x_k)+(L+1)\,g_L(r_{k-1})\to0,
\]
using $D(p,o(x_k))\le d(p,x_k)+\sup_md(x_k,T^mx_k)$. Hence $Tp=p$.
\end{proof}

For $L<\sqrt2$ the fixed point statement is~\cite[Cor.~4.5]{ejs} combined
with~\cite[Thm.~3.1]{dks}. The new content of Proposition~\ref{prop:orbitloc}
is the localization for $\sqrt2\le L<2$ at the scale $s_L/\sqrt{-\kappa}$, now for
possibly discontinuous maps on unbounded spaces. The constant $\sqrt2$ cannot be
raised to $\pi/2$ for orbit Lipschitzian maps, even in Hilbert space.

\begin{example}\label{ex:orbit}
On the closed unit ball of $\ell^2$, with unit vector basis $(e_j)$, let
$Te_j=e_{j+1}$ and $Tx=e_1$ for $x\notin\{e_1,e_2,\ldots\}$.
(This is~\cite[Example~4.7]{ejs} with $p=2$.) The image of $T$ consists of basis
vectors, each of which is moved, so $T$ has no fixed point. Every orbit
contains a tail of the basis, so for all $x,y$,
\[
  D(x,o(y))\ge\lim_j\|x-e_j\|=\sqrt{1+\|x\|^2}\ge1 .
\]
For $n\ge1$, $T^nx$ and $T^ny$ are basis vectors, so
$\|T^nx-T^ny\|\le\sqrt2\le\sqrt2\,D(x,o(y))$. Thus $T$ is orbit uniformly
$\sqrt2$-Lipschitzian, with equality for $n=1$, $x=0$, $y=e_1$. Consequently the
threshold for orbit uniformly Lipschitzian self-maps of bounded closed convex
subsets of Hilbert space is exactly $\sqrt2$.
\end{example}

The localization of Theorem~\ref{thm:localize} also holds for actions of
semigroups that are not generated by a single map. The next proposition extends
it to left reversible semitopological semigroups, the class considered by
Esp\'inola and Huczek~\cite[Thm.~4.5]{eh}, which includes all commutative
semigroups and all groups but need not be left amenable: such an action with
uniform constant $L<2$ has a point whose whole orbit stays below the same scale
as in Theorem~\ref{thm:localize}.

\begin{proposition}[Left reversible semigroups]\label{prop:leftrev}
Let $\kappa<0$, $C$ a nonempty bounded closed convex subset of a complete
$\CAT(\kappa)$ space, $S$ a left reversible semitopological semigroup, and
$(T_t)_{t\in S}$ an action on $C$ with $\Lip(T_t)\le L$, $1\le L<2$, such that
$t\mapsto T_tx$ is continuous. If $L<c(\sqrt{-\kappa}\,r_0)$, there is $y\in C$ with
$\sup_{s\in S}d(y,T_sy)\le g_L(\sqrt{-\kappa}\,r_0)/\sqrt{-\kappa}<r_0$.
\end{proposition}

\begin{proof}
Take $\kappa=-1$. Let $\mathcal I$ be the family of nonempty closed right
ideals of $S$. By left reversibility $I\cap J\in\mathcal I$ for $I,J\in\mathcal I$,
so $\mathcal I$ is directed by reverse inclusion. For $x\in C$ put
\[
  h_x(z)=\inf_{I\in\mathcal I}\sup_{t\in I}d(z,T_tx),
\]
a limit along a directed family. It is $1$-Lipschitz, and since the infimum of
a sum over a directed family is at most the sum of the infima, the $\CAT(0)$
inequality~(iv) of Section~\ref{sec:catk} passes to $h_x^2$. As for
asymptotic centers, $h_x^2$ has a unique minimizer $A(x)\in C$. Put $y=A(x)$
and $r=h_x(y)$.

Fix $s\in S$ and $\varepsilon>0$, and choose $I\in\mathcal I$ with
$d(y,T_tx)\le r+\varepsilon$ for $t\in I$. For $t\in I$,
$d(T_sy,T_{st}x)\le L\,d(y,T_tx)\le L(r+\varepsilon)$. The closure of $sI$ is a
closed right ideal, because right translations are continuous, and by
continuity of $t\mapsto T_tx$ the estimate holds on it. On
$J=I\cap\overline{sI}\in\mathcal I$ both estimates hold. If $b=d(y,T_sy)>0$, the
comparison argument of Proposition~\ref{prop:hlif}, applied along $[y,T_sy]$
with the points $T_ux$, $u\in J$, gives
$\cosh r\le\bigl(\cosh(r+\varepsilon)\sinh(b-\tau)+\cosh(L(r+\varepsilon))\sinh\tau\bigr)/\sinh b$
for $0\le\tau\le b$, and letting $\varepsilon\to0$ and $\tau\downarrow0$ yields
$\cosh r\cosh b\le\cosh(Lr)$. Hence $\sup_sd(A(x),T_sA(x))\le g_L(r)$, and
also $h_{A(x)}(A(A(x)))\le h_{A(x)}(A(x))\le g_L(r)$. These are the two
inequalities used in the proof of Theorem~\ref{thm:localize}, and the iteration
$x_{k+1}=A(x_k)$ concludes as there.
\end{proof}

\begin{remark}
(1) The scale $s_L/\sqrt{-\kappa}$ depends only on $L$ and $\kappa$, not on $C$,
and tends to $0$ as $\kappa\to-\infty$ for every fixed $L<2$. This is the
correct form of the dependence on $\kappa$ suggested by~\cite[Thm.~6.4]{efl}:
for $c(\sqrt{-\kappa})>L$ one gets $s_L/\sqrt{-\kappa}<1$, i.e.\ orbits localize below scale
$1$, not a fixed point. Under the normalization $\operatorname{diam}C=1$ the
statement is informative exactly when $s_L<\sqrt{-\kappa}$.

(2) For $L<\pi/2$ Ma's theorem gives a fixed point. For
$\pi/2\le L<2$ Corollary~\ref{cor:approx} is the best available statement, and
no fixed point can be guaranteed (Theorem~\ref{thm:neg}). It is consistent with
the examples: the map of Proposition~\ref{prop:hyp} lives on a ball of diameter
$2R$, while the localization scale is $s_L\ge s_{\pi/2}\approx1.34$.

(3) An $\mathbb R$-tree is $\CAT(\kappa)$ for all $\kappa$, so letting
$\kappa\to-\infty$ in Corollary~\ref{cor:approx} gives
$\inf_y\sup_jd(y,T^jy)=0$ for $L<2$. This is the Lif\v{s}ic-type content of
the value $2$ found in~\cite{dks}. Theorem~\ref{thm:tree} below shows that on
trees there are in fact fixed points for every $L$.
\end{remark}

\subsection{Error bounds in two regimes}\label{sec:tworegime}
For $\kappa<0$ and $L<\pi/2$ Ma's theorem gives $F=\operatorname{Fix}T\neq\emptyset$
and
\[
  \dist(x,F)\le\frac{\delta(x)}{\sqrt{1-q^2}},\qquad
  \delta(x)=\limsup_{n}d(T^nx,x),\quad q=\frac{2L}{\pi},
\]
since $(M_nd(T^nx,x)^2)^{1/2}\le\delta(x)$. The constant blows up as
$L\uparrow\pi/2$. By Theorem~\ref{thm:neg} and the transfer argument below
(Remark~\ref{rem:transfer}), no universal improvement is possible at small
scales. At scales large compared with $1/\sqrt{-\kappa}$, however, the
hyperbolic Lif\v{s}ic inequality contracts faster, and the blow-up can be
confined to an additive term at the curvature scale.

Below, $\rho_0$ is a dimensionless scale: it is measured in units of the
curvature radius $1/\sqrt{-\kappa}$, so that $\rho_0$ corresponds to the scale
$r_0=\rho_0/\sqrt{-\kappa}$ of Theorem~\ref{thm:localize}. For $\rho_0>0$ and
$L>1$ with $L<c(\rho_0)$ put
\[
  \lambda_L^*(\rho_0)=\sup_{s\ge\rho_0}\frac{g_L(s)}{s}=\frac{g_L(\rho_0)}{\rho_0}<1,
\]
by Lemma~\ref{lem:c}.

\begin{proposition}[Two-regime error bound]\label{prop:tworegime}
Let $\kappa<0$, $X$ a complete $\CAT(\kappa)$ space, $C\subset X$ nonempty,
bounded, closed and convex, and $T:C\to C$ with $\Lip(T^n)\le L$ for all $n\ge1$,
where $1<L<\pi/2$, and put $q=2L/\pi$. Let $\rho_0>0$ with $L<c(\rho_0)$ and
$\lambda=\lambda_L^*(\rho_0)$. Then $F=\operatorname{Fix}T\neq\emptyset$ and,
with $\delta(x)=\limsup_nd(T^nx,x)$, for every $x\in C$
\begin{equation}\label{eq:tworeg1}
  \dist(x,F)\;\le\;\frac{\delta(x)}{1-\lambda}
     \;+\;\frac{g_L(\rho_0)}{\sqrt{-\kappa}\,\sqrt{1-q^2}} .
\end{equation}
If moreover $s-g_L(s)\ge\log4$ for all $s\ge\rho_0$, then
\begin{equation}\label{eq:tworeg2}
  \dist(x,F)\;\le\;\delta(x)
     \;+\;\frac{g_L(\rho_0)}{\sqrt{-\kappa}\,\sqrt{1-q^2}} .
\end{equation}
The coefficient $1$ of $\delta(x)$ in~\eqref{eq:tworeg2} cannot be improved by any estimate
of the form $\dist(x,F)\le c\,\delta(x)+C'$ with $C'$ independent of the
diameter of $C$.
\end{proposition}

\begin{proof}
Take $\kappa=-1$. Let $x_0=x$, $x_{k+1}=A(x_k)$, $r_k=r(x_k)$,
$\delta_k=\delta(x_k)$ and $a_k=d(x_k,x_{k+1})$. Using $x_k$ as a candidate
center gives $r_k\le\delta_k$, and Proposition~\ref{prop:hlif} gives
$\delta_{k+1}\le g_L(r_k)$.

\emph{Step 1: $a_k^2+r_k^2\le\delta_k^2$.} Let
$H(z)=\limsup_nd(z,T^nx_k)^2$, so $H(x_{k+1})=r_k^2$ and $H(x_k)=\delta_k^2$.
For the point $m_t\in[x_{k+1},x_k]$ with $d(x_{k+1},m_t)=ta_k$, inequality~(iv)
of Section~\ref{sec:catk} and minimality of $x_{k+1}$ give
$r_k^2\le H(m_t)\le(1-t)r_k^2+t\delta_k^2-t(1-t)a_k^2$. Divide by $t$ and let
$t\downarrow0$.

\emph{Step 2: $\cosh r_k\cosh a_k\le\cosh\delta_k$.} Given $\varepsilon>0$, for
large $n$ we have $d(x_{k+1},T^nx_k)\le r_k+\varepsilon$ and
$d(x_k,T^nx_k)\le\delta_k+\varepsilon$. If $a_k>0$, Lemma~\ref{lem:stewart} and
the $\CAT(-1)$ inequality along $[x_{k+1},x_k]$ give, as in the proof of
Proposition~\ref{prop:hlif}, $\cosh r_k\le\bigl(\cosh(r_k+\varepsilon)\sinh(a_k-t)
+\cosh(\delta_k+\varepsilon)\sinh t\bigr)/\sinh a_k$ for $0\le t\le a_k$; let
$\varepsilon\to0$ and compare derivatives at $t=0$.

Let $K$ be the first index with $r_K<\rho_0$. For $k<K$,
$r_{k+1}\le\delta_{k+1}\le g_L(r_k)\le\lambda r_k$, so $K$ is finite, and
$\delta_{K+1}\le g_L(r_K)\le g_L(\rho_0)$ because $g_L$ is nondecreasing. Ma's
bound at $x_{K+1}$ gives $\dist(x_{K+1},F)\le g_L(\rho_0)/\sqrt{1-q^2}$, so it
remains to bound $d(x,x_{K+1})\le\sum_{k=0}^Ka_k$.

By Step~1, $a_k\le\delta_k$, and $\delta_k\le\lambda^k\delta_0$ for $k\le K$,
which gives $d(x,x_{K+1})\le\delta_0/(1-\lambda)$ and~\eqref{eq:tworeg1}.
Under the additional hypothesis, Step~2 and $\operatorname{arccosh}y\le\log(2y)$,
$\cosh\delta/\cosh r\le2e^{\delta-r}$ give $a_k\le\delta_k-r_k+\log4$. For
$k<K$, $\delta_{k+1}\le g_L(r_k)\le r_k-\log4$, hence $a_k+\delta_{k+1}\le\delta_k$.
Summing, $\sum_{k<K}a_k\le\delta_0-\delta_K$, and $a_K\le\delta_K$ by Step~1, so
$d(x,x_{K+1})\le\delta_0$, which gives~\eqref{eq:tworeg2}.

For optimality, let $C=[0,D]$ be an interval, which is $\CAT(\kappa)$ for every
$\kappa$, and let $T\equiv0$. Then $F=\{0\}$ and $\dist(x,F)=x=\delta(x)$, so
$c\ge1-C'/D$ for every $D$.
\end{proof}

\begin{remark}\label{rem:tworegime}
The hypothesis $s-g_L(s)\ge\log4$ for $s\ge\rho_0$ holds for all large
$\rho_0$, since $s-g_L(s)\ge(1-\lambda_L^*(\rho_0))s$ and $\lambda^*_L(\rho_0)\to L-1<1$.
Already~\eqref{eq:tworeg1} improves the leading coefficient of Ma's bound for
large displacements: as $\rho_0\to\infty$ its coefficient tends to $1/(2-L)$,
and $1/(2-L)<1/\sqrt{1-(2L/\pi)^2}$ for every $1\le L<\pi/2$, because the
quadratic $(2-L)^2-1+(2L/\pi)^2$ has positive leading coefficient and negative
discriminant $4-48/\pi^2$. In~\eqref{eq:tworeg2} the blow-up of
$1/\sqrt{1-q^2}$ as $L\uparrow\pi/2$ affects only the additive term, which lives at
the curvature scale $1/\sqrt{-\kappa}$, and the leading coefficient is the
optimal value $1$.
\end{remark}

\begin{remark}[Transfer of Hilbert examples]\label{rem:transfer}
Let $D$ be a bounded closed convex subset of a Hilbert space $H$ and
$T:D\to D$ uniformly $L$-Lipschitzian. After scaling, $D$ lies in the ball
$\overline B_H(0,\varepsilon)$, and $T\circ P_D$ is a self-map of that ball with
the same iterate constants and the same fixed points. Conjugating with the
exponential map of $\mathbb H^\infty_\kappa$ at a point, which identifies
$\overline B_H(0,\varepsilon)$ with a ball of $\mathbb H^\infty_\kappa$ and is
bi-Lipschitz with distortion
$\sinh(\sqrt{-\kappa}\,\varepsilon)/(\sqrt{-\kappa}\,\varepsilon)=1+O(\varepsilon^2)$,
produces a map on a bounded closed convex subset of a $\CAT(\kappa)$ space. Its
iterate constants, displacements and distances to the fixed point set agree
with those of $T$ up to factors $1+O(\varepsilon^2)$. Hence every
scale-invariant constant (threshold, error constant, H\"older exponent of a
retraction) that is optimal for Hilbert spaces is also a lower bound for the
optimal constant in $\CAT(\kappa)$, $\kappa<0$. Only constants that see the
scale $1/\sqrt{-\kappa}$, as the additive term in
Proposition~\ref{prop:tworegime}, can improve.
\end{remark}

\begin{remark}[The H\"older retraction]\label{rem:retraction}
For $\kappa<0$ the factor $A\operatorname{diam}(C)^{1-\theta}$ in Ma's H\"older
retraction~\cite[Thm.~6]{ma} cannot be replaced by a quantity bounded
independently of the diameter, such as
$A\min\{\operatorname{diam}(C),C_0/\sqrt{-\kappa}\}^{1-\theta}$, for any fixed
$0<\theta<1$. Indeed, take $C=[0,D]$, which is $\CAT(\kappa)$ for every $\kappa$,
and $T=\mathrm{id}$. The only retraction onto $\operatorname{Fix}T=C$ is the
identity, and the estimate at the endpoints would give
$D\le A\,C_0^{1-\theta}D^\theta$, which fails as $D\to\infty$. Estimates
restricted to small distances, or mixed Lipschitz--H\"older estimates, are
different questions. Note also that Ma's update of invariant means lives in an
averaged space of $C$-valued functions that is $\CAT(0)$ but contains flat
planes even when $X$ is $\CAT(-1)$, so the angle estimate there cannot see the
negative curvature.
\end{remark}

\subsection{\texorpdfstring{$\mathbb R$}{R}-trees}
A complete $\mathbb R$-tree is $\CAT(\kappa)$ for every $\kappa\in\mathbb R$,
and a closed convex subset of it is again a complete $\mathbb R$-tree. Here there
is no Lipschitz threshold at all, again without any bound on the size of $C$
other than boundedness. The following is known~\cite{kirk,ek}; we include a
short self-contained proof.

\begin{theorem}\label{thm:tree}
Let $C$ be a nonempty bounded closed convex subset of a complete
$\mathbb R$-tree. Every continuous map $f:C\to C$ has a fixed point. In
particular every $T:C\to C$ with $\sup_n\Lip(T^n)<\infty$ (indeed every
Lipschitz $T$) has a fixed point, and the analogue of $\Lambda$ for
$\mathbb R$-trees is $+\infty$.
\end{theorem}

We use two facts about an $\mathbb R$-tree $Y$: it is uniquely geodesic, and
$z\in[x,y]$ if and only if $d(x,z)+d(z,y)=d(x,y)$; and for a geodesic segment
$I$ and a point $w$ there is a unique \emph{gate} $g=\pi_I(w)\in I$ with
$[w,a]=[w,g]\cup[g,a]$ for every $a\in I$. The gate map $\pi_I$ is the metric
projection onto the closed convex set $I$, hence $1$-Lipschitz~\cite[Prop.~II.2.4]{bh}.

\begin{proof}
Fix $x_0\in C$ and order $C$ by $x\preceq y$ iff $x\in[x_0,y]$. This is a
partial order: transitivity holds because $x\in[x_0,y]$ implies
$[x_0,x]\subset[x_0,y]$ by uniqueness of geodesics. Let
\[
  A=\{x\in C:\ x\in[x_0,f(x)]\}=\{x\in C:\ d(x_0,x)+d(x,f(x))=d(x_0,f(x))\}.
\]
Then $x_0\in A$, and $A$ is closed because $f$ is continuous.

\emph{Chains in $A$ have upper bounds in $A$.} Let $\mathcal K\subset A$ be a
chain and $s=\sup_{x\in\mathcal K}d(x_0,x)\le\operatorname{diam}C<\infty$.
If the supremum is attained at $x^*$, then $x\preceq x^*$ for all
$x\in\mathcal K$ (comparability and $d(x_0,x)\le d(x_0,x^*)$). Otherwise take
$x_n\in\mathcal K$ with $d(x_0,x_n)\uparrow s$. They are increasing for
$\preceq$, so $d(x_n,x_m)=|d(x_0,x_n)-d(x_0,x_m)|$ and $(x_n)$ is Cauchy, with
limit $z\in A$ since $C$ is complete and $A$ closed. Every $x\in\mathcal K$
satisfies $x\preceq x_n$ for large $n$, i.e.\
$d(x_0,x)+d(x,x_n)=d(x_0,x_n)$; letting $n\to\infty$ gives $x\preceq z$.

By Zorn's lemma $A$ has a maximal element $z$. Suppose $f(z)\ne z$ and put
$\delta=d(z,f(z))>0$. By continuity choose $0<\eta<\delta/3$ with
$d(f(y),f(z))<\delta/3$ whenever $d(y,z)\le\eta$, and let $y\in[z,f(z)]\subset C$
with $d(z,y)=\eta$. Let $I=[x_0,f(z)]$; since $z\in A$, $I\supset[z,f(z)]\ni y$.
The gate $g=\pi_I(f(y))$ satisfies $d(g,f(z))\le d(f(y),f(z))<\delta/3$,
while $d(y,f(z))=\delta-\eta>2\delta/3$. Hence $g\in[y,f(z)]$, so
$y\in[x_0,g]$, and $[x_0,f(y)]=[x_0,g]\cup[g,f(y)]\ni y$. Thus $y\in A$ and
$z\prec y$, contradicting maximality. Therefore $f(z)=z$.
\end{proof}

The structure of fixed point sets on trees follows from a change of metric
that makes a uniformly Lipschitzian semigroup nonexpansive while keeping the
tree structure.

\begin{lemma}[Change of metric]\label{lem:treemetric}
Let $(X,d)$ be a complete $\mathbb R$-tree and $S$ a semigroup of self-maps of
$X$ with $\Lip(s)\le L$ for all $s\in S$, where $L\ge1$. Let $S^1=S\cup\{\mathrm{id}\}$,
$d^*(x,y)=\sup_{s\in S^1}d(sx,sy)$, and
\[
  D(x,y)=\sup\Bigl\{\sum_{i=1}^md^*(x_{i-1},x_i):\ x=x_0,x_1,\ldots,x_m=y
  \text{ in this order on }[x,y]\Bigr\}.
\]
Then $d\le D\le Ld$, $(X,D)$ is a complete $\mathbb R$-tree with the same arcs
as $(X,d)$, and every $s\in S$ is nonexpansive for $D$. If $S$ is a group, every
$s\in S$ is an isometry for $D$.
\end{lemma}

\begin{proof}
Since $d\le d^*\le Ld$ and $d$ is additive along arcs, $d\le D\le Ld$; in
particular $D$ is complete and induces the topology of $d$. By refining
partitions, $D$ is additive along arcs: $D(x,y)=D(x,z)+D(z,y)$ for
$z\in[x,y]$. For the triangle inequality, let $c$ be the centre of the tripod
spanned by $x,y,z$; then $c\in[x,y]\cap[y,z]$ and $[x,z]=[x,c]\cup[c,z]$, so
$D(x,z)=D(x,c)+D(c,z)\le D(x,y)+D(y,z)$. Each arc $[x,y]$, parametrized by
$D$-distance from $x$, is a $D$-geodesic. Conversely a $D$-geodesic is an arc
for the common topology, hence equals the unique arc $[x,y]$. Thus $(X,D)$ is an
$\mathbb R$-tree with the same arcs.

For $s\in S$ and $u,v\in X$, $d^*(su,sv)=\sup_{t\in S^1}d(tsu,tsv)\le d^*(u,v)$
because $ts\in S$. Let $p$ be a path from $a$ to $b$, and $a=y_0,\ldots,y_m=b$
points in order on $[a,b]$. Each interior $y_i$ separates $a$ from $b$, so $p$
visits $y_1,\ldots,y_{m-1}$ at increasing times, and the $d^*$-length of $p$,
i.e.\ the supremum of $\sum d^*(p(\tau_{i-1}),p(\tau_i))$ over partitions of the
parameter interval, is at least $\sum d^*(y_{i-1},y_i)$. Hence it is at least
$D(a,b)$. Applying this to $p=s\circ[x,y]$ gives
$D(sx,sy)\le\text{$d^*$-length of }s([x,y])\le D(x,y)$. For a group, apply
the same to $s^{-1}$.
\end{proof}

\begin{theorem}[Uniformly Lipschitzian semigroups on $\mathbb R$-trees]\label{thm:treesemigroup}
Let $(X,d)$ be a complete $\mathbb R$-tree, $S$ a semigroup of self-maps with
$\Lip(s)\le L$ for all $s\in S$, for any $L\ge1$, and
$F=\bigcap_{s\in S}\operatorname{Fix}s$.
\begin{enumerate}
\item[(a)] $F$ is closed and convex. Hence, if nonempty, it is a nonexpansive
retract of $(X,d)$. In particular $\operatorname{Fix}T$ is convex for every
uniformly Lipschitzian self-map $T$ of $X$.
\item[(b)] If $S$ is a group with one bounded orbit, then $F\neq\emptyset$.
\end{enumerate}
\end{theorem}

\begin{proof}
(a) Let $D$ be as in Lemma~\ref{lem:treemetric}, $a,b\in F$, $z\in[a,b]$ and
$s\in S$. Then
$D(a,b)\le D(a,sz)+D(sz,b)\le D(a,z)+D(z,b)=D(a,b)$, so
$D(a,sz)=D(a,z)$ and $D(sz,b)=D(z,b)$. Hence $sz$ lies on $[a,b]$ at
$D$-distance $D(a,z)$ from $a$, so $sz=z$. Thus $F$ is convex, and closed by
continuity; nearest point projections onto closed convex subsets of complete
$\CAT(0)$ spaces are nonexpansive retractions~\cite[Prop.~II.2.4]{bh}. For a
single map take $S=\{T^n:n\ge1\}$.

(b) In $(X,D)$ the group acts by isometries, and an orbit bounded for $d$ is
bounded for $D$. A bounded subset of a complete $\CAT(0)$ space has a unique
circumcentre~\cite[Prop.~II.2.7]{bh}. Since every element of the group maps the
orbit onto itself and is a $D$-isometry, it fixes the circumcentre.
\end{proof}

\begin{remark}
In general hyperconvex spaces Wi\'snicki and Wo\'sko obtain, for $L<\sqrt2$,
that $\operatorname{Fix}G$ is nonempty and a H\"older continuous
retract~\cite{ww}. On $\mathbb R$-trees, which are
hyperconvex~\cite{kirkhyper}, Theorem~\ref{thm:treesemigroup} gives a
nonexpansive retraction and, for groups, existence, for every $L$. The change of
metric also gives another proof of the existence part of Theorem~\ref{thm:tree}
for uniformly Lipschitzian maps: $T$ is nonexpansive on the bounded complete
$\mathbb R$-tree $(C,D)$.
\end{remark}

\begin{remark}
Theorem~\ref{thm:tree} is consistent with Theorem~\ref{thm:neg}, but trees are
not the limit of hyperbolic balls in this problem. At a fixed scale $r$ the
Lif\v{s}ic value $c(\sqrt{-\kappa}\,r)$ of Remark~\ref{rem:lif} tends to
$2=\varkappa(\mathbb R\text{-tree})$~\cite{dks} as $\kappa\to-\infty$, and the
constant of the Baillon map on the whole ball of radius $\rho$ tends to
$+\infty$. Yet every hyperbolic ball contains almost flat small balls, which
by Lemma~\ref{lem:local} pin its threshold at $\pi/2$ for every $\kappa<0$.
What distinguishes trees is that they have no almost flat pieces at any
scale. The Lif\v{s}ic route gives
only $L<2$ on trees; the order-theoretic argument above removes the threshold
entirely.
\end{remark}

\begin{remark}[Finite dimension]\label{rem:finite}
In finite dimension there is no threshold either, and the reason is
compactness. A bounded closed convex subset $C$ of $M^n_\kappa$, $n<\infty$, or
more generally of a proper complete $\CAT(\kappa)$ space, $\kappa\le0$, is
compact, and compact convex subsets of $\CAT(0)$ spaces have the fixed point
property for continuous maps~\cite{kirk}. So every continuous $T:C\to C$ has a
fixed point, whatever its Lipschitz constants. The Baillon maps of
Propositions~\ref{prop:capmap} and~\ref{prop:hyp} need infinitely many
orthogonal directions, and the computation of~\cite[Prop.~6.1]{efl} in the
model plane $M^2_\kappa$ cannot see them.
\end{remark}

\section{Cosine barycenters in \texorpdfstring{$\CAT(1)$}{CAT(1)}}\label{sec:cosbary}

The lift also identifies the barycenter used in Ma's argument with an
intrinsic object in $X$. Take $\kappa=1$ and let $\mu$ be a mean on $C$. For
$y\in X$ put $\Psi(y)=\mu_x\cos(\min\{d(x,y),\pi\})$.

\begin{proposition}\label{prop:cosbary}
$\Psi$ attains its maximum $\sigma\ge\cos R>0$ at a unique point $\beta\in C$.
The barycenter of $\iota_*\mu$ in $\cone$, i.e.\ the minimizer of
$E(v)=\mu_x|\iota x-v|^2$, is $b=[\beta,\sigma]$, with $E(b)=1-\sigma^2$.
Moreover
\[
  \mu_x\cos\bigl(\min\{d(x,y),\pi\}\bigr)\;\le\;\sigma\,\cos d(\beta,y)
  \qquad(y\in X,\ d(\beta,y)\le\pi).
\]
On the unit sphere of a Hilbert space this is the identity
$\mu_x\langle x,y\rangle=\langle m,y\rangle$, $m=\mu_x x$, with
$\beta=m/\|m\|$ and $\sigma=\|m\|$.
\end{proposition}

\begin{proof}
For $v=[y,\lambda]$, $E(v)=1+\lambda^2-2\lambda\Psi(y)$. The barycenter $b$
exists and is unique in the complete $\CAT(0)$ space $\cone$ (Ma's argument
in~\cite[\S5]{ma}), and satisfies $E(v)\ge E(b)+|b-v|^2$ for all $v$. Since
$\hC$ is closed, convex and contains $\iota(C)$, projection onto $\hC$ does not
increase $E$, so $b\in\hC$; write $b=[\beta,\lambda_b]$ with $\beta\in C$,
$\lambda_b\ge\cos R$. Minimizing over $\lambda$ for fixed $y$ gives
$\inf E=1-(\sup\Psi)_+^2$, attained only at $[y,\Psi(y)]$ with
$\Psi(y)=\sup\Psi$; thus $\lambda_b=\Psi(\beta)=\sup\Psi=:\sigma$, and
uniqueness of $b$ gives uniqueness of $\beta$. Also $\sigma\ge\Psi(p)\ge\cos R$.
Finally, inserting $v=[y,\lambda]$ in $E(v)\ge E(b)+|b-v|^2$ gives
$1+\lambda^2-2\lambda\Psi(y)\ge1-\sigma^2+\sigma^2+\lambda^2-2\lambda\sigma\cos
d(\beta,y)$; divide by $2\lambda>0$.
\end{proof}

\begin{remark}
Proposition~\ref{prop:cosbary} is the spherical Pythagorean law
$\cos c\le\cos a\cos b$ in averaged form, with spread angle
$\omega=\arccos\sigma$. Applied to a $T$-invariant mean and $y=T\beta$ it
gives $\sigma\bigl(1-\cos d(\beta,T\beta)\bigr)\le
\mu_x\bigl[\cos d(x,\beta)-\cos(L\,d(x,\beta))\bigr]$, the $\CAT(1)$ analogue
of Ma's bound for the displacement of the barycenter~\cite[\S5]{ma}. The only loss in Theorem~\ref{thm:main} is the
factor $1/\cos R$ from the radial projection on $\hC$, which reaches radius
$\cos R$. (For the round cap, $\hC$ is exactly the closed convex hull of
$\iota(K_R)$, so this loss is intrinsic to the lift.)
On round caps the logarithm map at the centre replaces this factor by
$R/\sin R$ (Theorem~\ref{thm:roundcap}). In a general $\CAT(1)$ space $\log_p$ is still
$(R/\sin R)$-Lipschitz on $\overline B(p,R)$ (by angle comparison), but it is not
injective and has no Lipschitz retraction back onto $C$, so that argument does
not extend directly.
\end{remark}

\paragraph{Question.} Is $\Lambda(R)=\frac{\pi}{2}\frac{\sin R}{R}$? A positive
answer would follow from a version of Ma's angular estimate run directly in
an averaged space over $X$, using the cosine barycenter of
Proposition~\ref{prop:cosbary} in place of the cone barycenter, provided the
length of the interpolation curve can be compared with $\sin\omega$ with
constant $R/\sin R$ rather than $1/\cos R$.

\section*{Acknowledgements}
\addcontentsline{toc}{section}{Acknowledgements}
R.~Esp\'inola thanks the projects ``Programa Operativo PPIT-FEDER Andaluc\'ia
2021--2027'' SOL2024-31596 and SOL2024-31708 for partially supporting this
research. He also thanks the IMUS--Mar\'ia de Maeztu grant CEX2024-001517-M
(Apoyo a Unidades de Excelencia Mar\'ia de Maeztu) for supporting this research,
funded by MICIU/AEI/10.13039/501100011033, and the project ``An\'alisis Funcional M\'etrico: Aplicaciones a la
optimizaci\'on y a la resoluci\'on de problemas no lineales''
(PID2023-148294NB-I00), funded by MICIU/AEI/10.13039/501100011033 and by
ERDF/EU.

\section*{Use of generative AI}
\addcontentsline{toc}{section}{Use of generative AI}
This work was carried out with substantial assistance from Claude Opus~5.5
(Anthropic), used through the Claude desktop application. The authors chose the
problems, supplied the literature and directed the work; the model proposed
and wrote most of the arguments, ran numerical checks in Python, and drafted
the manuscript. The authors have checked the mathematics and take full
responsibility for the content.

\end{document}